\documentclass[leqno]{article}

\usepackage{amsmath,amssymb,amsthm,amsfonts,mathtools}

\usepackage[english]{babel}

\usepackage{fancyhdr}

\usepackage{cite}

\allowdisplaybreaks[3]

\newtheorem{thm}{Theorem}[section]
\newtheorem{prop}[thm]{Proposition}
\newtheorem{cor}[thm]{Corollary}
\newtheorem{lem}[thm]{Lemma}

\theoremstyle{remark}

\newtheorem{rem}[thm]{\bf Remark}

\newcommand{\thmref}[1]{Theorem~\ref{#1}}
\newcommand{\propref}[1]{Proposition~\ref{#1}}
\newcommand{\corref}[1]{Corollary~\ref{#1}}
\newcommand{\lemref}[1]{Lemma~\ref{#1}}
\newcommand{\remref}[1]{Remark~\ref{#1}}

\newcommand{\N}{\mathbb{N}}
\newcommand{\R}{\mathbb{R}}
\newcommand{\Z}{\mathbb{Z}}

\DeclareMathOperator*{\Lip}{Lip}

\numberwithin{equation}{section}

\begin{document}

\title{Improved results about the rate of approximation of Kantorovich sampling operators in weighted $L_p$-spaces and spaces of continuous functions}
\author{Borislav R. Draganov}
\date{}
\maketitle

\thispagestyle{fancy}
\fancyhf{}
\renewcommand{\headrulewidth}{0pt}
\lhead{}
\renewcommand{\footrulewidth}{.5pt}
\lfoot{This study is financed by the European Union-NextGenerationEU, through the National Recovery and Resilience Plan of the Republic of Bulgaria, project No BG-RRP-2.004-0008.}

\begin{abstract}
We establish refinements of recent results on the characterization of the rate of approximation of the Kantorovich sampling operators for functions in Lipschitz classes in weighted $L_p$-spaces and weighted spaces of continuous functions, which are based on the decay of the kernel of the operator at infinity. The weight is of power-type with nonpositive exponents at infinity. The results obtained improve earlier ones even in the unweighted case and help extend known estimates of the rate of approximation of the Kantorovich sampling operator to other kernels. As an essential part of the proof of the main results, we establish a Jackson type estimate of the rate of the simultaneous approximation of the Kantorovich sampling operators in Lipschitz classes in weighted $L_p$-spaces and weighted spaces of continuous functions.
\end{abstract}

\bigskip \noindent {\footnotesize \leftskip25pt \rightskip25pt \textsl{AMS} \textit{classification}: 41A17, 41A25, 41A27, 41A28, 41A81\\[2pt]
}

\bigskip

\section{Introduction}

We consider approximation by the Kantorovich sampling operator, introduced by Bardaro, Butzer, Stens and Vinti \cite{Ba-Bu-St-Vi},
\[
(S_w^\chi f)(x)\vcentcolon=\sum_{k\in\Z} \frac{w}{\theta_k}\int_{t_k/w}^{t_{k+1}/w}f(u)\,du\,\chi(wx-t_k),\quad x\in \R,\quad w>0,
\]
where $0<\theta\le\theta_k\vcentcolon =t_{k+1}-t_k\le\Theta$ for all $k\in\Z$; $\theta$ and $\Theta$ are constants. We assume that $f$ is locally Lebesgue integrable and $\chi:\R\to\R$ is continuous. The latter is called the kernel of the sampling operator. We will use its  discrete algebraic moment of order $j\in\N_0$ w.r.t.~$\tau\vcentcolon =\{t_k\}_{k\in\Z}$, defined by
\begin{equation*}
m_j^\tau(\chi,u)\vcentcolon =\sum_{k\in \Z} (t_k-u)^j \chi(u-t_k),\quad u\in \R,
\end{equation*}
provided the series is convergent for all $u\in \R$, and its discrete absolute moment of order $\sigma\ge 0$ w.r.t.~the set of nodes $\tau$, defined by 
\begin{equation*}
M_\sigma^\tau(\chi)\vcentcolon =\sup_{u\in\R}\sum_{k\in\Z}|t_k-u|^\sigma |\chi(u-t_k)|.
\end{equation*}

If $t_k=k$, $k\in\Z$, we will omit the supscript in the notation of the moments:
\begin{align*}
&m_j(\chi,u)\vcentcolon =\sum_{k\in \Z} (k-u)^j \chi(u-k),\quad u\in \R,
\intertext{and}
&M_\sigma(\chi)\vcentcolon =\sup_{u\in\R}\sum_{k\in\Z}|k-u|^\sigma |\chi(u-k)|.
\end{align*}

As is known \cite[Theorem 4.1, Corollary 5.2]{Ba-Bu-St-Vi}, if $f\in L_p(\R)$, where $1\le p\le\infty$, and the kernel, besides continuous on $\R$, is such that $m_0^\tau(\chi,u)\equiv 1$ and $M_\sigma^\tau(\chi)<\infty$ with some positive $\sigma$, then $S_w^\chi f$ is well defined, $S_w^\chi f\in L_p(\R)$ and
\[
\lim_{w\to\infty} \|S_w^\chi f - f\|_p=0,
\]
where $\|\circ\|_p$ is the standard $L_p$-norm on $\R$. In the case, when $p=\infty$ and $f$ is uniformly continuous and bounded on $\R$, we have that the convergence is uniform.

Later on, quantitative results about the rate of convergence were established. Most of them are stated in terms of the classical modulus of smoothness. Let us recall its definition. The symmetric finite difference of $f\in L_p(\R)$ of step $h\ge 0$ is given by $\Delta_h f(x)\vcentcolon =f(x+h/2)-f(x-h/2)$. Further, we set $\Delta^r_h f\vcentcolon = \Delta_h(\Delta^{r-1}_h f)$, where $r\in\N_+$. The classical modulus of smoothness of $f\in L_p(\R)$ of order $r\in\N_+$ is defined by
\[
\omega_r(f,t)_p \vcentcolon = \sup_{0<h\le t}\|\Delta^r_h f\|_p,\quad t>0.
\] 
Equivalently, it can be defined by forward or backward finite differences.

By \cite[Theorem 5.1]{Co-Vi:2}, under certain assumptions on the kernel of the operator, we have for $S_w^\chi$ with $t_k=k$ the following direct error estimate
\[
\|S_w^\chi f-f\|_p \le c\omega_r(f,1/w)_p,\quad f\in L_p(\R),\ w>0,
\]
where $c$ is a positive constant whose value is independent of $f$ and $w$, and $1\le p\le\infty$.

Other approximation properties of the Kantorovich sampling operator, most\-ly with $t_k=k$, in $L_p(\R)$, $1\le p<\infty$, and in the space of the uniformly continuous and bounded functions on $\R$ were extensively studied (see \cite{Ba-Co-Vi,Co-Mi-Vi,Co-Vi:1,Co-Vi,Co-Vi:SFour,Co-Vi:2}). Similar results about the closely related Durrmeyer sampling operators were established in \cite{Ba-Fa-Ma,Co-Pi-Vi:1,Co-Pi-Vi:2,Co-Vi:3,Gu-Ba,Ka,Sh-Gu}, and about multivariate forms of $S_w^\chi$ in \cite{An-Co-Vi}. General multivariate quasi-projection operators were considered in \cite{Ko-Sk:1,Ko-Sk:2,Ko-Sk:3,Ko-Sk:5}.

We will estimate the rate of approximation of $S_w^\chi$ in the $L_p$-spaces with the weight
\begin{equation*}
\rho_{\alpha,\beta}(x):=\begin{cases}
|x|^{-\alpha}, & x<-1,\\[5pt]
1, &-1\le x\le 1,\\[5pt]
x^{-\beta}, & x>1,
\end{cases}
\end{equation*}
where $\alpha,\beta\ge 0$. We denote the space of all locally Lebesgue integrable functions $f$ on $\R$ such that $\rho_{\alpha,\beta}f\in L_p(\R)$ by $L_{p,\alpha,\beta}(\R)$ and set $\|f\|_{p,\alpha,\beta}\vcentcolon = \|\rho_{\alpha,\beta}f\|_p$.

We will use the modulus of smoothness in these spaces, which is based on the symmetric finite differences. It is defined by
\[
\omega_r(f,t)_{p,\alpha,\beta} \vcentcolon = \sup_{0<h\le t}\|\Delta^r_h f\|_{p,\alpha,\beta},\quad t>0.
\] 

Let $C(\R)$ denote the space of the continuous, not necessarily bounded, functions on $\R$. The following direct estimate holds \cite[Theorem 1.1 with $r=0$ and $s$ replaced with $r$, and Proposition 3.1]{Dr:KSO2}.

\smallskip\noindent
\textbf{Theorem A.}
\textit{
Let $r\in\N_+$, $1\le p\le\infty$, and $\alpha,\beta\ge 0$. Let $\chi\in C(\R)$ be such that}:

\begin{enumerate}
\renewcommand{\labelenumi}{\textit{(\roman{enumi})}}

\item \textit{$\chi(u)=O(|u|^{-\gamma})$, as $u\to\pm\infty$, where $\gamma>r+1+\max\{\alpha,\beta\}$},

\item $m_0^\tau(\chi,u)\equiv 1$,

\item $\displaystyle{\sum_{\ell=0}^j \binom{j+1}{\ell} \sum_{k\in\Z}\theta_k^{j-\ell} (t_k-u)^\ell\chi(u-t_k)\equiv 0,\quad j=1,\dotsc,r-1}$, \textit{if} $r\ge 2$.

\end{enumerate}

\textit{Then for all $f\in L_{p,\alpha,\beta}(\R)$ and $w\ge 1$ the series defining $S_w^\chi f(x)$ is uniformly convergent on the compact intervals of $\R$, $S_w^\chi f\in L_{p,\alpha,\beta}(\R)\cap C(\R)$ and there holds
\[
\|S_w^{\chi} f-f\|_{p,\alpha,\beta} \le c\omega_r(f,1/w)_{p,\alpha,\beta},
\]
where $c$ is a positive constant whose value is independent of $f$ and $w$.}

\smallskip

A related strong converse estimate was stated in \cite[Theorem 1.2]{Dr:KSO3} (and, only for the unweighted case, in \cite[Theorem 3.7]{Ac-Dr:2} with $\ell=0$). Qualitative and quantitative results about the approximation by $S_w^\chi$ with $t_k=k$ and certain particular forms of the weight $\rho_{\alpha,\beta}$ or other types of weight were established in \cite{Ac-Al-Ar-Co-Tu-Vi:KSS,Al-Tu-Ac-Pa,Tu-Ac:2}, and for quasi-projection operators in \cite{Ko-Sk:4}. In a very recent paper, Kolomoitsev \cite{Ko} considered approximation by Kantorovich-type sampling operators, which include $S_w^{\chi}$ in the case of equidistant nodes $t_k$. He proved a precise characterization of the rate of approximation of these operators in a general class of Banach spaces and, in particular, in $L_{p,\alpha,\beta}(\R)$, $1\le p<\infty$. These results allow establishing stronger assertions than the ones presented here for $S_w^{\chi}$ with certain types of kernels and equidistant nodes in the Lebesgue spaces, but not in spaces of continuous functions.

In the present paper, we will establish a characterization of the rate of approximation of $S_w^\chi$ for functions in Lipschitz spaces in $L_{p,\alpha,\beta}(\R)$ under weaker assumptions on the decay of the kernel at infinity than in Theorem A. That will enable us to extend earlier results to other kernels. For example, in the unweighted case $\alpha=\beta=0$ and the equidistant nodes $t_k=k$, there are important classical kernels $\chi$, which satisfy assumption (ii) above but not (i) with $r=1$, neither in its weaker but sufficient form $M_1(\chi)<\infty$; so Theorem~A and the other general results I am aware of (e.g., \cite[Theorem 5.1]{Co-Vi:2} and \cite[Theorems 3.1 and 3.2]{Co-Pi-Vi:2}) are not applicable. Similarly, there are classical kernels with (ii) and (iii) with $r=2$, which do not satisfy (i), neither the weaker $M_2(\chi)<\infty$, but there exists, however, some $\lambda\in (1,2)$ such that $M_\lambda(\chi)<\infty$. In this case, Theorem~A and \cite[Theorem 5.1]{Co-Vi:2} yield an error bound of order $w^{-1}$ at best. We will improve this order to $w^{-\lambda}$. In addition, we will establish a corresponding inverse result, wgich, to the best of my knowledge, also improves earlier results of the same type. 

In the next section, we define the Lipschitz spaces we will use and state the main results we obtain. Section~\ref{AR} contains several technical results and an embedding inequality. In Section~\ref{BA}, we refine known basic estimates, related to the approximation by $S_w^\chi$, which we will need to prove the main results. Their proof is then provided in Section~\ref{MRprf}. The last section contains examples, which demonstrate how the results presented here improve or extend earlier ones to classical kernels.

\section{Main results}\label{MR}

First, let us state the definition of the Lipschitz spaces we will consider. Let $AC_{loc}^m(\R)$, where $m\in\N_0$, denote the space of the functions, which are $m$ times differentiable on $\R$ and their derivatives up to order $m$ are absolutely continuous on every closed finite interval. For $\lambda>0$, let $r_\lambda\in\N_0$ and $\varrho_\lambda\in (0,1]$ be the unique numbers such that $\lambda=r_\lambda+\varrho_\lambda$. Thus, we set $r_\lambda\vcentcolon = \lceil\lambda\rceil - 1$, where $\lceil\lambda\rceil$ denotes the smallest integer which is not less than $\lambda$, and $\varrho_\lambda\vcentcolon = \lambda-r_\lambda$. Let $1\le p\le\infty$. The Lipschitz space $\Lip(\lambda,L_{p,\alpha,\beta}(\R))$ consists of the functions $f\in L_{p,\alpha,\beta}(\R)$ such that $f\in AC_{loc}^{r_\lambda-1}(\R)$ and $f^{(r_\lambda)}\in L_{p,\alpha,\beta}(\R)$, if $r_\lambda\ge 1$, and
\begin{equation}\label{defLip}
\omega_1(f^{(r_\lambda)},t)_{p,\alpha,\beta}\le C_f\, t^{\varrho_\lambda},\quad 0<t\le 1,
\end{equation}
with some non-negative constant $C_f$, whose value generally depends on $f$. Sometimes these spaces are called H\"older spaces. We require \eqref{defLip} for $t\le 1$ because, in the case when $\alpha$ or $\beta$ is positive, there can exist functions $f\in L_{p,\alpha,\beta}(\R)$, for which $t^{-\varrho_\lambda}\omega_1(f^{(r_\lambda)},t)_{p,\alpha,\beta}\to\infty$, as $t\to\infty$. In considering the Lipschitz spaces we are interested in capturing the global smoothness of the function without imposing additional restrictions on its behavior at infinity.

If $\alpha=\beta=0$, then, we can, equivalently, define $\Lip(\lambda,L_p(\R))$ as the class of functions $f\in L_p(\R)$ such that $f\in AC_{loc}^{r_\lambda-1}(\R)$ and $f^{(r_\lambda)}\in L_p(\R)$, if $r_\lambda\ge 1$, and
\[
\omega_1(f^{(r_\lambda)},t)_p\le C_f\, t^{\varrho_\lambda},\quad t>0.
\]

Let us explicitly note that there is another type of Lipschitz spaces---they are called generalized Lipschitz spaces. They are equivalent to the ones defined above if $\lambda$ is not an integer (see, e.g., \cite[Chapter 2, \S\,9]{De-Lo:CA}).

In the case $p=\infty$, it is customary to replace $L_{\infty,\alpha,\beta}(\R)$ with the space of the (uniformly) continuous functions $f$ on $\R$ such that $\rho_{\alpha,\beta}f$ is bounded on $\R$. We denote this space with $CB_{\alpha,\beta}(\R)$. If $\alpha=\beta=0$, we omit the subscript. The results we will establish hold for both definitions. 

We will state the estimates of the rate of approximation of $S_w^\chi$ in the space $\Lip(\lambda,L_{p,\alpha,\beta}(\R))$ by a $K$-functional. The semi-norm in it is given by
\begin{equation}\label{Lipsn2}
|f|^{(\lambda)}_{p,\alpha,\beta} 
\vcentcolon = \sup_{t>0}\frac{\omega_1(f^{(r_\lambda)},t)_{p,\alpha,\beta}}{(1+t^\delta)\,t^{\varrho_\lambda}},
\end{equation}
where $\delta\vcentcolon =\max\{\alpha,\beta\}$. We introduce the factor $1+t^\delta$ in order to have
\[
\frac{\omega_1(f^{(r_\lambda)},t)_{p,\alpha,\beta}}{(1+t^\delta)\,t^{\varrho_\lambda}}<\infty,\quad t>1,
\]
for all $f\in L_{p,\alpha,\beta}(\R)$ such that, if $r_\lambda\ge 1$, then $f\in AC_{loc}^{r_\lambda-1}(\R)$ and $f^{(r_\lambda)}\in L_{p,\alpha,\beta}(\R)$. Thus, we have
\[
f\in \Lip(\lambda,L_{p,\alpha,\beta}(\R))\quad\iff\quad |f|^{(\lambda)}_{p,\alpha,\beta}<\infty.
\]
Alternatively, we can take the supremum in \eqref{Lipsn2} on $t\in (0,1]$ and discard the factor $1+t^\delta$. However, that leads to certain technical complications in the statements of the main results and their proof.

Another approach to deal with the case of a nontrivial weight, that is, $\rho_{\alpha,\beta}\not\equiv 1$, is to use the following modification of the modulus of continuity
\[
\tilde\omega_1(f,t)_{p,\alpha,\beta} \vcentcolon = \sup_{0<h\le t}\big\|(1+h)^{-\delta}\Delta^r_h f\big\|_{p,\alpha,\beta},\quad t>0.
\]
We prefer to retain the classical definition.

The $K$-functional we will use is defined by
\[
K_\lambda(f,t)_{p,\alpha,\beta}\vcentcolon = \inf\big\{\|f-g\|_{p,\alpha,\beta} + t|g|^{(\lambda)}_{p,\alpha,\beta} : g\in\Lip(\lambda,L_{p,\alpha,\beta}(\R))\big\},
\]
where $f\in L_{p,\alpha,\beta}(\R)$ and $t>0$. 

We will also use the spaces $C^s(\R)$, $s\in\N_0$, of the functions, which are $s$ times continuously differentiable on $\R$, as  we do not require the derivatives to be bounded.

One of the main results obtained in the paper is the following direct estimate of the rate of approximation of $S_w^\chi$.

\begin{thm}\label{tdirLip}
Let $1\le p\le\infty$, $\lambda>0$ and $\alpha,\beta\ge 0$. Let $\chi\in C(\R)$ be such that:

\begin{enumerate}
\renewcommand{\labelenumi}{(\roman{enumi})}

\item $\chi(u)=O(|u|^{-\gamma})$, as $u\to\pm\infty$, where $\gamma>\lambda+1+2\max\{\alpha,\beta\}$,

\item $m_0^\tau(\chi,u)\equiv 1$,

\item $\displaystyle{\sum_{\ell=0}^j \binom{j+1}{\ell} \sum_{k\in\Z}\theta_k^{j-\ell} (t_k-u)^\ell\chi(u-t_k)\equiv 0,\quad j=1,\dotsc,\lceil\lambda\rceil-1}$, if $\lambda>1$.

\end{enumerate}

Then, for all $f\in L_{p,\alpha,\beta}(\R)$ and $w\ge 1$, the series defining $S_w^\chi f(x)$ is uniformly convergent on the compact intervals of $\R$, $S_w^\chi f\in L_{p,\alpha,\beta}(\R)\cap C(\R)$ and
\begin{equation}\label{eqdir}
\|S_w^\chi f-f\|_{p,\alpha,\beta} \le c K_\lambda (f,w^{-\lambda})_{p,\alpha,\beta},
\end{equation}
where $c$ is a positive constant whose value is independent of $f$ and $w$.
\end{thm}

\begin{rem}\label{r1}
In the case of equidistant nodes with $\theta_k=1$, $k\in\Z$, assumption (iii) takes the form
\[
\sum_{\ell=0}^j \binom{j+1}{\ell} m_\ell^\tau(\chi,u)\equiv 0,\quad j=1,\dotsc,\lceil\lambda\rceil-1,\quad \lambda>1.
\]
If, in addition, $t_k=k$, $k\in\Z$, and $\gamma>\lceil\lambda\rceil$, then it is quite straightforward to show, by means of the Poisson summation formula, that the condition
\[
m_0(\chi,u)\equiv 1,\quad\sum_{\ell=0}^j \binom{j+1}{\ell} m_\ell(\chi,u)\equiv 0,\quad j=1,\dotsc,\lceil\lambda\rceil-1,
\]
is equivalent to
\begin{equation*}
\begin{cases}
\widehat{\chi}(0)=1, \\
\noalign{\vskip3pt}
\displaystyle{\sum_{\ell=0}^j (-i)^\ell\binom{j+1}{\ell} \widehat{\chi}^{(\ell)}(0)=0},\quad j=1,\dotsc,\lceil\lambda\rceil-1,\ \lambda>1, \\
\noalign{\vskip3pt}
\widehat{\chi}^{(j)}(2\pi k)=0,\quad k\in\Z,\ k\neq 0,\ j=0,\dotsc,\lceil\lambda\rceil-1
\end{cases}
\end{equation*}
(cf.~\cite[Lemma 5.3]{Ac-Dr:2} with $r=0$ and $s=\lceil\lambda\rceil$). Here $\widehat\chi$ is the Fourier transform of $\chi$, defined by
\[
\widehat{\chi}(v)\vcentcolon = \int_\R \chi(u)e^{-ivu} du,\quad v\in\R.
\]
Since $\chi\in C(\R)$ and $\chi(u)=O(|u|^{-\gamma})$, as $u\to\pm\infty$, with $\gamma>\lceil\lambda\rceil$, its Fourier transform is defined and belongs to $C^{\lceil\lambda\rceil-1}(\R)$---see, e.g., \cite[Proposition 5.1.17]{Bu-Ne}.
\end{rem}

In addition, we will establish the following complementary weak converse estimate to the direct one \eqref{eqdir}. 

\begin{thm}\label{tconvLip}
Let $1\le p\le\infty$, $\lambda>0$ and $\alpha,\beta\ge 0$. Let $\chi\in C^{\lceil\lambda\rceil}(\R)$ be such that:

\begin{enumerate}
\renewcommand{\labelenumi}{(\roman{enumi})}

\item $\chi^{(j)}(u)=O(|u|^{-\gamma})$, as $u\to\pm\infty$, where $\gamma>\lambda +1+2\max\{\alpha,\beta\}$, for $j=0,\lceil\lambda\rceil -1,\lceil\lambda\rceil$,

\item $m_0^\tau(\chi,u)\equiv 1$,

\item $\displaystyle{\sum_{\ell=0}^j \binom{j+1}{\ell} \sum_{k\in\Z}\theta_k^{j-\ell} (t_k-u)^\ell\chi(u-t_k)\equiv 0,\quad j=1,\dotsc,\lceil\lambda\rceil-1}$, if $\lambda>1$,

\end{enumerate}

Then for all $f\in L_{p,\alpha,\beta}(\R)$ and $v,w\ge 1$ there hold $S_w^\chi f\in L_{p,\alpha,\beta}(\R)$ and
\begin{equation*}
K_\lambda(f,w^{-\lambda})_{p,\alpha,\beta}
\le \|S_v^\chi f-f\|_{p,\alpha,\beta}+c\left(\frac{v}{w}\right)^\lambda K_\lambda(f,v^{-\lambda})_{p,\alpha,\beta}.  
\end{equation*}
Above, $c$ is a positive constant, whose value is independent of $f$, $v$ and $w$.
\end{thm}

In the proof of this theorem, we use a Jackson-type estimate for the simultaneous approximation by $S_w^\chi$. It is of independent interest. It is stated in \propref{pJ} below together with the corresponding result for the approximation rate of the operator.

Theorems~\ref{tdirLip} and \ref{tconvLip} yield the following direct, converse, and equivalence relations.

\begin{cor}\label{cOequiv}
Let $1\le p\le\infty$, $\lambda>0$ and $\alpha,\beta\ge 0$. Let $\chi\in C^{\lceil\lambda\rceil}(\R)$ be such that:

\begin{enumerate}
\renewcommand{\labelenumi}{(\roman{enumi})}

\item $\chi^{(j)}(u)=O(|u|^{-\gamma})$, as $u\to\pm\infty$, where $\gamma>\lambda +1+2\max\{\alpha,\beta\}$, for $j=0,\lceil\lambda\rceil -1,\lceil\lambda\rceil$,

\item $m_0^\tau(\chi,u)\equiv 1$,

\item $\displaystyle{\sum_{\ell=0}^j \binom{j+1}{\ell} \sum_{k\in\Z}\theta_k^{j-\ell} (t_k-u)^\ell\chi(u-t_k)\equiv 0,\quad j=1,\dotsc,\lceil\lambda\rceil-1}$, if $\lambda>1$,

\end{enumerate}

The following assertions hold:

\begin{enumerate}
\renewcommand{\labelenumi}{(\alph{enumi})}

\item If $f\in\Lip(\mu,L_{p,\alpha,\beta}(\R))$, where $0<\mu\le\lambda$, then $\|S_w^\chi f-f\|_{p,\alpha,\beta}=O(w^{-\mu})$.

\item If $\|S_w^\chi f-f\|_{p,\alpha,\beta}=O(w^{-\mu})$, where $0<\mu<\lambda$, then $\omega_{\lceil\lambda\rceil}(f,t)=O(t^\mu)$.

\end{enumerate}
\end{cor}

\begin{cor}\label{cOequiv2}
Let $1\le p\le\infty$, $0<\mu<\lambda$ and $\mu$ is not an integer. Let $\chi\in C^{\lceil\lambda\rceil}(\R)$ be such that:

\begin{enumerate}
\renewcommand{\labelenumi}{(\roman{enumi})}

\item $\chi^{(j)}(u)=O(|u|^{-\gamma})$, as $u\to\pm\infty$, where $\gamma>\lambda +1$, for $j=0,\lceil\lambda\rceil -1,\lceil\lambda\rceil$,

\item $m_0^\tau(\chi,u)\equiv 1$,

\item $\displaystyle{\sum_{\ell=0}^j \binom{j+1}{\ell} \sum_{k\in\Z}\theta_k^{j-\ell} (t_k-u)^\ell\chi(u-t_k)\equiv 0,\quad j=1,\dotsc,\lceil\lambda\rceil-1}$, if $\lambda>1$,

\end{enumerate}

If $f\in L_p(\R)$, then
\[
\|S_w^\chi f-f\|_p=O(w^{-\mu}) \iff f\in\Lip(\mu,L_p(\R)).
\]
\end{cor}

\begin{rem}
In the case $p=\infty$, Theorems~\ref{tdirLip} and \ref{tconvLip}, and \corref{cOequiv} remain valid with $CB_{\alpha,\beta}(\R)$ in place of $L_{\infty,\alpha,\beta}(\R)$. Likewise, \corref{cOequiv2} holds with $CB(\R)$ in place of $L_\infty(\R)$.
\end{rem}

The proof of Theorems~\ref{tdirLip} and \ref{tconvLip}, and Corollaries~\ref{cOequiv} and \ref{cOequiv2} are given in Section~\ref{MRprf}. \corref{cOequiv2} holds in $L_{p,\alpha,\beta}(\R)$, $1\le p\le\infty$, for any $\alpha,\beta\ge 0$. However, the proof of the implication $(\Rightarrow)$ we give, in the unweighted case, uses the Johnen-Scherer inequality and the Marchaud inequality, and I was not able to find their generalization to $\omega_r(f,t)_{p,\alpha,\beta}$ anywhere. These inequalities can be proved similarly to their original forms, or derived from \cite[Theorems 6.3.1 and 6.4.2]{Di-To:Mod}, but that would make the paper too long.

Analogous results for the generalized sampling operator 
\[
G_w^\chi f(x)\vcentcolon = \sum_{k\in\Z} f\left(\frac{k}{w}\right)\chi(wx-k),\quad x\in\R,\ w>0,
\]
in $CB(\R)$ were established in \cite{Dr:KSO4}.

\section{Auxiliary assertions}\label{AR}

This section includes several technical lemmas we will use to establish approximation inequalities for the Kantorovich sampling operator. In addition, we state an embedding inequality.

Henceforward, $c$ stands for a positive constant, not necessarily the same at each occurrence, whose value does not depend on the approximated function, its variable, and the order of the operator in the specified domains.

The first auxiliary result is an elementary observation about the growth of the weight $\rho_{\alpha,\beta}$ w.r.t.~translations of its argument.

\begin{lem}\label{lrho}
Let $\alpha,\beta\ge 0$ and $\delta\vcentcolon = \max\{\alpha,\beta\}$. Then for all $x,h\in\R$, there holds $\rho_{\alpha,\beta}(x+h)\le c(1+|h|^\delta)\rho_{\alpha,\beta}(x)$, where $c$ is a positive constant, whose value is independent of $x$ and $h$.
\end{lem}

\begin{proof}
First, we show that
\begin{equation}\label{eq3.l1}
\rho_{\alpha,\beta}(x+h)\le c(1+h^\alpha)\rho_{\alpha,\beta}(x),\quad x\in\R,\ h>0.
\end{equation}

Let $h>0$. The weight $\rho_{\alpha,\beta}(x)$ is monotonically decreasing on $[-1,\infty)$; hence 
\[
\rho_{\alpha,\beta}(x+h)\le \rho_{\alpha,\beta}(x),\quad x\ge -1,\ h>0.
\]

If $x<-1<1\le x+h$, then
\[
\rho_{\alpha,\beta}(x+h)=\frac{|x|^\alpha}{(x+h)^\beta}\,\rho_{\alpha,\beta}(x)\le (-x)^\alpha \rho_{\alpha,\beta}(x)
\le h^\alpha \rho_{\alpha,\beta}(x)
\]
because $-x<1-x\le h$.

If $x<-1\le x+h\le 1$, then
\[
\rho_{\alpha,\beta}(x+h)=|x|^\alpha \rho_{\alpha,\beta}(x)\le (1+h)^\alpha \rho_{\alpha,\beta}(x)
\]
because $-x\le 1+h$.

Finally, if $x+h<-1$, then
\[
\rho_{\alpha,\beta}(x+h)=\left(\frac{x}{x+h}\right)^\alpha \rho_{\alpha,\beta}(x)
= \left(1+\frac{h}{-(x+h)}\right)^\alpha\rho_{\alpha,\beta}(x)\le (1+h)^\alpha\rho_{\alpha,\beta}(x).
\]

Thus, we have established \eqref{eq3.l1}.

Next, let $h<0$. We use that $\rho_{\alpha,\beta}(x)=\rho_{\beta,\alpha}(-x)$ and \eqref{eq3.l1} to arrive at
\[
\rho_{\alpha,\beta}(x+h)=\rho_{\beta,\alpha}(-x-h)\le c(1+(-h)^\beta)\rho_{\beta,\alpha}(-x)
= c(1+|h|^\beta)\rho_{\alpha,\beta}(x).
\]
The latter and \eqref{eq3.l1} yield the assertion of the lemma.
\end{proof}

Next, we show a property of the identity in assumption (iii) in the theorems and corollaries in the previous section w.r.t.~differentiation of the kernel.

\begin{lem}\label{lkerid}
Let $r,s\in\N_+$, $s\le r$ and $\chi\in C^s(\R)$ be such that:
\begin{enumerate}
\renewcommand{\labelenumi}{(\roman{enumi})}

\item $\chi(u)=O(|u|^{-\gamma})$ and $\chi^{(s)}(u)=O(|u|^{-\gamma})$, as $u\to\pm\infty$, where $\gamma>r+1$,

\item $m_0^\tau(\chi,u)\equiv 1$,

\item $\displaystyle{\sum_{\ell=0}^j \binom{j+1}{\ell} \sum_{k\in\Z} \theta_k^{j-\ell} (t_k-u)^\ell\chi(u-t_k)\equiv 0,\quad j=1,\dotsc,r}$.

\end{enumerate}

Then
\[
\sum_{\ell=0}^j \binom{j+1}{\ell} \sum_{k\in\Z} \theta_k^{j-\ell} (t_k-u)^\ell\chi^{(s)}(u-t_k)\equiv
\begin{cases}
0, &j=0,\dotsc,r,\ j\ne s,\\
(s+1)!, &j=s.
\end{cases}
\]
\end{lem}

\begin{proof}
By virtue of (i), we have that the series
\[
\sum_{k\in\Z}  |t_k-u|^r |\chi(u-t_k)|,\quad\text{and}\quad
\sum_{k\in\Z} |t_k-u|^r |\chi^{(s)}(u-t_k)|,\quad
\]
are uniformly convergent on the compact intervals. Then so are all the series (see, e.g., \cite[Lemma 2.6]{Dr:KSO1})
\[
\sum_{k\in\Z}  |t_k-u|^\ell |\chi^{(n)}(u-t_k)|,\quad \ell=0,\dotsc,r,\ n=0,\dotsc,s,
\]
Since $0<\theta_k\le\Theta$ for all $k$, then the series
\[
\sum_{k\in\Z} \theta_k^{j-\ell} (t_k-u)^\ell \chi^{(n)}(u-t_k),\quad \ell=0,\dotsc,r,\ n=0,\dotsc,s,
\]
are uniformly convergent on the compact intervals, as well; hence, we can differentiate them term-by-term $(s-n)$ times, respectively.

We set
\[
\mathcal{S}_{j,n}(u)\vcentcolon = 
\begin{cases}
\displaystyle{\frac{1}{(j+1)!}\sum_{\ell=0}^j \binom{j+1}{\ell} \sum_{k\in\Z} \theta_k^{j-\ell} (t_k-u)^\ell\chi^{(n)}(u-t_k)}, &j=0,\dotsc,r,\\
0, &j\in\Z,\ j<0,
\end{cases}
\]
where $n=0,\dotsc,s$.

Direct calculations show that
\[
\mathcal{S}'_{j,n}(u)=\mathcal{S}_{j,n+1}(u)-\mathcal{S}_{j-1,n}(u),\quad j\le r,\ n=0,\dotsc,s-1.
\]
We use that $\mathcal{S}_{j,0}(u)\equiv\mathrm{const}$ for $j\le r$, to derive from the above identity, consecutively for $n=1,\dotsc,s$, the relations
\[
\mathcal{S}_{j,n}(u)=\mathcal{S}_{j-1,n-1}(u),\quad j\le r,\ n=1,\dotsc,s.
\]
Then, by virtue of $\mathcal{S}_{0,0}(u)\equiv 1$ and $\mathcal{S}_{j,0}(u)\equiv 0$ for $j\ne 0$ and $j\le r$, we get
\[
\mathcal{S}_{j,s}(u)=\mathcal{S}_{j-s,0}(u)\equiv
\begin{cases}
1, &j=s,\\
0, &j\ne s,\ j\le r;
\end{cases}
\]
hence the assertion of the lemma follows.
\end{proof}

The next lemma shows that the conclusion of the latter can be generalized in the case $s=r$.

\begin{lem}\label{lgenmom}
Let $r\in\N_+$ and let $\eta:\R\to\R$ be such that $M_r(\eta)<\infty$ and 
\begin{equation}\label{eq3.29}
\sum_{\ell=0}^j \binom{j+1}{\ell} \sum_{k\in\Z}\theta_k^{j-\ell} (t_k-u)^\ell\eta(u-t_k)\equiv
\begin{cases}
0, &j=0,\dotsc,r-1,\\
\kappa, &j=r,
\end{cases}
\end{equation}
where $\kappa\in\R$. Then
\[
\sum_{\ell=0}^j \binom{j+1}{\ell} \sum_{k\in\Z}\theta_k^{j-\ell} (t_k-v)^\ell\eta(u-t_k)\equiv 
\begin{cases}
0, &j=0,\dotsc,r-1,\\
\kappa, &j=r.
\end{cases}
\]
\end{lem}

\begin{proof}
The proof uses routine manipulations. First, we apply the binomial formula to get
\begin{multline*}
\sum_{\ell=0}^j \binom{j+1}{\ell} \sum_{k\in\Z}\theta_k^{j-\ell} (t_k-v)^\ell\eta(u-t_k)\\
=\sum_{\ell=0}^j \binom{j+1}{\ell} \sum_{n=0}^\ell \binom{\ell}{n} (u-v)^{\ell-n}
\sum_{k\in\Z}\theta_k^{j-\ell} (t_k-u)^n\eta(u-t_k).
\end{multline*}
Next, we interchange the order of summation on $\ell$ and $n$, and then replace $\ell$ with $\ell+n$ to arrive at
\begin{align*}
&\sum_{\ell=0}^j \binom{j+1}{\ell} \sum_{n=0}^\ell \binom{\ell}{n} (u-v)^{\ell-n}
\sum_{k\in\Z}\theta_k^{j-\ell} (t_k-u)^n\eta(u-t_k)\\
&\qquad =\sum_{n=0}^j \sum_{\ell=n}^j \binom{j+1}{\ell} \binom{\ell}{n} (u-v)^{\ell-n}
\sum_{k\in\Z}\theta_k^{j-\ell} (t_k-u)^n\eta(u-t_k)\\
&\qquad =\sum_{n=0}^j \sum_{\ell=0}^{j-n} \binom{j+1}{\ell+n} \binom{\ell+n}{n} (u-v)^\ell 
\sum_{k\in\Z}\theta_k^{j-\ell-n} (t_k-u)^n\eta(u-t_k).
\end{align*}

Further, we observe that
\[
\binom{j+1}{\ell+n} \binom{\ell+n}{n} = \binom{j+1}{\ell} \binom{j-\ell+1}{n},
\]
interchange again the order of summation on $n$ and $\ell$ and replace $\ell$ with $j-\ell$ to arrive at
\begin{align*}
&\sum_{\ell=0}^j \binom{j+1}{\ell} \sum_{k\in\Z}\theta_k^{j-\ell} (t_k-v)^\ell\eta(u-t_k)\\
&\quad =\sum_{\ell=0}^j \binom{j+1}{\ell} (u-v)^\ell \sum_{n=0}^{j-\ell}  \binom{(j-\ell)+1}{n} 
\sum_{k\in\Z}\theta_k^{(j-\ell)-n} (t_k-u)^n\eta(u-t_k)\\
&\quad =\sum_{\ell=0}^j \binom{j+1}{\ell+1} (u-v)^{j-\ell} \sum_{n=0}^\ell  \binom{\ell+1}{n} 
\sum_{k\in\Z}\theta_k^{\ell-n} (t_k-u)^n\eta(u-t_k)\\
&\quad \equiv 
\begin{cases}
0, &j=0,\dotsc,r-1,\\
\kappa, &j=r,
\end{cases}
\end{align*}
where, at the last relation, we have applied \eqref{eq3.29}.
\end{proof}

We finish this section with an embedding inequality. It is quite standard and can be easily derived from known results (see, e.g., \cite[Lemma 2]{Di-To:KwM}). We include its short proof for the reader's convenience.

\begin{prop}\label{pEmb}
Let $1\le p\le\infty$, $r\in\N_+$, $r\ge 2$ and $\alpha,\beta\ge 0$. Let $g\in L_{p,\alpha,\beta}(\R)$ be such that $g\in AC_{loc}^{r-1}(\R)$ and $g^{(r)}\in L_{p,\alpha,\beta}(\R)$. Then
\begin{equation}\label{eq.E1}
\big\|g^{(s)}\big\|_{p,\alpha,\beta}\le c\big(\|g\|_{p,\alpha,\beta} + \big\|g^{(r)}\big\|_{p,\alpha,\beta}\big),\quad s=1,\dotsc,r-1,
\end{equation}
where $c$ is a positive constant, whose value is independent of $g$. 

In particular, there holds $g^{(s)}\in L_{p,\alpha,\beta}(\R)$, $s=1,\dotsc,r-1$.
\end{prop}
 
\begin{proof}
As is known (see, e.g., \cite[Chapter 2, Theorem 5.6]{De-Lo:CA}), we have
\begin{equation}\label{eq.E2}
\big\|g^{(s)}\big\|_{p,[k,k+1]}\le c\big(\|g\|_{p,[k,k+1]} + \big\|g^{(r)}\big\|_{p,[k,k+1]}\big),\quad s=1,\dotsc,r-1,\ k\in\Z,
\end{equation}
where $c$ is a constant, whose value does not depend on $g$ and $k$, and $\|\circ\|_{p,[a,b]}$ denotes the $L_p$-norm on the interval $[a,b]$.

For $p=\infty$ we use \eqref{eq.E2} to get, with some constant $c$, independent of $g$ and $k$, the estimate
\begin{align*}
&\big\|\rho_{\alpha,\beta}g^{(s)}\big\|_{\infty,[k,k+1]} \\
&\qquad\le \max\{\rho_{\alpha,\beta}(k),\rho_{\alpha,\beta}(k+1)\}\,\big\|g^{(s)}\big\|_{\infty,[k,k+1]}\\
&\qquad\le c\max\{\rho_{\alpha,\beta}(k),\rho_{\alpha,\beta}(k+1)\}\,\big(\|g\|_{\infty,[k,k+1]} + \big\|g^{(r)}\big\|_{\infty,[k,k+1]}\big)\\
&\qquad\le c\,\frac{\max\{\rho_{\alpha,\beta}(k),\rho_{\alpha,\beta}(k+1)\}\,}{\min\{\rho_{\alpha,\beta}(k),\rho_{\alpha,\beta}(k+1)\}}\,
\big(\|\rho_{\alpha,\beta}g\|_{\infty,[k,k+1]} + \big\|\rho_{\alpha,\beta}g^{(r)}\big\|_{\infty,[k,k+1]}\big)\\
&\qquad\le c\big(\|g\|_{\infty,\alpha,\beta} + \big\|g^{(r)}\big\|_{\infty,\alpha,\beta}\big)
,\quad k\in\Z,
\end{align*}
where, at the last step, we have applied \lemref{lrho}. Hence, \eqref{eq.E1} follows for $p=\infty$.

Similarly, for $1\le p<\infty$, we arrive at
\begin{align*}
&\big\|\rho_{\alpha,\beta}g^{(s)}\big\|_{p,[k,k+1]}^p \\
&\qquad\le c\left(\frac{\max\{\rho_{\alpha,\beta}(k),\rho_{\alpha,\beta}(k+1)\}\,}{\min\{\rho_{\alpha,\beta}(k),\rho_{\alpha,\beta}(k+1)\}}\right)^p
\big(\|\rho_{\alpha,\beta}g\|_{p,[k,k+1]}^p + \big\|\rho_{\alpha,\beta}g^{(r)}\big\|_{p,[k,k+1]}^p\big)\\
&\qquad\le c\,\big(\|\rho_{\alpha,\beta}g\|_{p,[k,k+1]}^p + \big\|\rho_{\alpha,\beta}g^{(r)}\big\|_{p,[k,k+1]}^p\big),\quad 
k\in\Z.
\end{align*}

We sum on $k\in\Z$ and thus get
\[
\big\|g^{(s)}\big\|_{p,\alpha,\beta}^p\le c\big(\|g\|_{p,\alpha,\beta}^p + \big\|g^{(r)}\big\|_{p,\alpha,\beta}^p\big);
\]
hence \eqref{eq.E1} follows for $1\le p<\infty$.
\end{proof}

\section{Several basic approximation properties of $S_w^\chi$}\label{BA}

In \cite[Propositions 3.1 and 3.3]{Dr:KSO2}, we showed that if $w\ge 1$, $\chi\in C(\R)$ is such that $\chi(u)=O(|u|^{-\gamma})$, as $u\to\pm\infty$, where $\gamma>1+\max\{\alpha,\beta\}$, and $f\in L_{p,\alpha,\beta}(\R)$, $1\le p\le\infty$, then the series, defining $S_w^\chi f(x)$, is uniformly convergent on the compact intervals of $\R$, $S_w^\chi f\in L_{p,\alpha,\beta}(\R)\cap C(\R)$ and
\begin{equation}\label{eqBound}
\|S_w^\chi f\|_{p,\alpha,\beta} \le c\,\|f\|_{p,\alpha,\beta}.
\end{equation}

Next, we will prove a Jackson-type estimate for the simultaneous approximation for the operator $S_w^{\chi}$. 

\begin{prop}\label{pJ}
Let $1\le p\le\infty$, $\lambda>0$, $\alpha,\beta\ge 0$ and $s\in\N_0$ be such that $s<\lambda$. Let $\chi\in C^s(\R)$ be such that:
\begin{enumerate}
\renewcommand{\labelenumi}{(\roman{enumi})}

\item $\chi(u)=O(|u|^{-\gamma})$ and $\chi^{(s)}(u)=O(|u|^{-\gamma})$, as $u\to\pm\infty$, where $\gamma>\lambda + 1 + 2\max\{\alpha,\beta\}$,

\item $m_0^\tau(\chi,u)\equiv 1$,

\item $\displaystyle{\sum_{\ell=0}^j \binom{j+1}{\ell} \sum_{k\in\Z}\theta_k^{j-\ell} (t_k-u)^\ell\chi(u-t_k)\equiv 0,\quad j=1,\dotsc,\lceil\lambda\rceil-1}$, if $\lambda>1$.

\end{enumerate}

Then for all $g\in \Lip(\lambda,L_{p,\alpha,\beta}(\R))$ and $w\ge 1$ there hold $S_w^{\chi}g\in C^s(\R)$, $(S_w^{\chi}g)^{(s)}\in L_{p,\alpha,\beta}(\R)$ and
\begin{equation}\label{eqJ}
\big\|(S_w^{\chi}g)^{(s)}-g^{(s)}\big\|_{p,\alpha,\beta} \le \frac{c}{w^{\lambda-s}}\,|g|^{(\lambda)}_{p,\alpha,\beta},
\end{equation}
where $c$ is a positive constant, whose value is independent of $g$ and $w$.
\end{prop}

\begin{proof}
We set $r\vcentcolon = r_\lambda\vcentcolon = \lceil\lambda\rceil - 1$ and $\varrho\vcentcolon =\varrho_\lambda \vcentcolon= \lambda-r$.

First, we show that $S_w^\chi f\in C^s(\R)$ and
\begin{equation}\label{eq3.14}
(S_w^\chi g)^{(s)}(x)=w^s \sum_{k\in\Z} \frac{w}{\theta_k}\int_{t_k/w}^{t_{k+1}/w} g(u)\,du\,\chi^{(s)}(wx-t_k),\quad x\in\R,\ w\ge 1.
\end{equation}

If $s=0$, then, as we observed earlier in this section, $\chi\in C(\R)$ and $\chi(u)=O(|u|^{-\gamma})$, as $u\to\pm\infty$, with $\gamma>1+\max\{\alpha,\beta\}$ imply that the series
\begin{equation}\label{eq3.S}
\sum_{k\in\Z} \frac{w}{\theta_k}\int_{t_k/w}^{t_{k+1}/w} g(u)\,du\,\chi(wx-t_k)
\end{equation}
is uniformly convergent on any compact interval for any $g\in L_{p,\alpha,\beta}(\R)$ and $w\ge 1$. Therefore, $S_w^\chi g\in C(\R)$, $w\ge 1$. Relation \eqref{eq3.14} is trivial for $s=0$.

If $s\ge 1$, similarly, since $\chi^{(s)}\in C(\R)$ and $\chi^{(s)}(u)=O(|u|^{-\gamma})$, as $u\to\pm\infty$, with $\gamma>1+\max\{\alpha,\beta\}$, then the series
\[
\sum_{k\in\Z} \frac{w}{\theta_k}\int_{t_k/w}^{t_{k+1}/w} g(u)\,du\,\chi^{(s)}(wx-t_k)
\]
is uniformly convergent on any compact interval for any $g\in L_{p,\alpha,\beta}(\R)$ and $w\ge 1$. In addition, by virtue of (i), the series in \eqref{eq3.S} is convergent on $\R$. Consequently, $S_w^\chi g\in C^s(\R)$, $w\ge 1$, and \eqref{eq3.14} holds.

Next, we will derive two identities. In the case $0<\lambda\le 1$, we use (ii) to get
\begin{equation}\label{eq3.1}
S_w^{\chi}g(x)-g(x)=\sum_{k\in\Z} \frac{w}{\theta_k}\int_{t_k/w}^{t_{k+1}/w}(g(u)-g(x))\,du\,\chi(wx-t_k),\quad x\in\R.
\end{equation}
Let us note that $s=0$ if $\lambda\le 1$. 

In the case $\lambda>1$, we apply Taylor's formula to get
\begin{equation}\label{eqT}
g(u)=\sum_{j=0}^r \frac{g^{(j)}(x)}{j!}(u-x)^j + \frac{1}{(r-1)!}\,\int_x^u (u-v)^{r-1} \big[g^{(r)}(v)-g^{(r)}(x)\big] dv.
\end{equation}
Then we use \eqref{eqT} to represent the integral in the definition of $S_w^\chi g$ in the form
\begin{multline}\label{eq3.2}
\frac{w}{\theta_k}\,\int_{t_k/w}^{t_{k+1}/w} g(u)\,du \\
= \frac{w}{\theta_k}\sum_{j=0}^r \frac{g^{(j)}(x)}{(j+1)!}
\left(\left(\frac{t_{k+1}}{w}-x\right)^{j+1}-\left(\frac{t_k}{w}-x\right)^{j+1}\right)+\widetilde{R}_{r,k,w}g(x),
\end{multline}
where
\begin{multline}\label{eq3.3}
\widetilde{R}_{r,k,w}g(x)\\
\vcentcolon =\frac{1}{(r-1)!}\,\frac{w}{\theta_k}\,
\int_{t_k/w}^{t_{k+1}/w}\left(\int_x^u (u-v)^{r-1} \big[g^{(r)}(v)-g^{(r)}(x)\big] dv\right)du.
\end{multline}

Next, by the binomial formula, we calculate
\begin{equation}\label{eq3.23}
\begin{split}
\left(\frac{t_{k+1}}{w}-x\right)^{j+1}-\left(\frac{t_k}{w}-x\right)^{j+1}
&=\left[\frac{\theta_k}{w}+\left(\frac{t_k}{w}-x\right)\right]^{j+1} - \left(\frac{t_k}{w}-x\right)^{j+1}\\
&=\frac{1}{w^{j+1}} \sum_{\ell=0}^j \binom{j+1}{\ell}\theta_k^{j+1-\ell}(t_k-wx)^\ell.
\end{split}
\end{equation}

We use this representation to write \eqref{eq3.2} in the form
\begin{multline}\label{eq3.34}
\frac{w}{\theta_k}\,\int_{t_k/w}^{t_{k+1}/w} g(u)\,du \\
= \sum_{j=0}^r \frac{g^{(j)}(x)}{(j+1)!\,w^j}
\sum_{\ell=0}^j \binom{j+1}{\ell}\theta_k^{j-\ell}(t_k-wx)^\ell + \widetilde{R}_{r,k,w}g(x).
\end{multline}

Therefore, by (ii) and (iii), we arrive at
\begin{align*}
(S_w^\chi g)(x)&=\sum_{j=0}^r \frac{g^{(j)}(x)}{(j+1)!\,w^j} 
\sum_{\ell=0}^j \binom{j+1}{\ell} \sum_{k\in\Z} \theta_k^{j-\ell}(t_k-wx)^\ell \chi(wx-t_k)\\
&\qquad\qquad + \sum_{k\in\Z}\widetilde{R}_{r,k,w}g(x)\,\chi(wx-t_k)\\
&= g(x) + \sum_{k\in\Z}\widetilde{R}_{r,k,w}g(x)\,\chi(wx-t_k);
\end{align*}
hence we get the representation
\begin{equation}\label{eq3.4}
S_w^\chi g(x)-g(x)=\sum_{k\in\Z} \widetilde{R}_{r,k,w}g(x)\,\chi(wx-t_k),\quad x\in\R.
\end{equation}

Similarly, if $s\ge 1$, then $r\ge 1$ and we apply \lemref{lkerid} to deduce from \eqref{eq3.14} and \eqref{eq3.34} the identity
\begin{align*}
(S_w^\chi g)^{(s)}(x)&=w^s\sum_{j=0}^r \frac{g^{(j)}(x)}{(j+1)!\,w^j} 
\sum_{\ell=0}^j \binom{j+1}{\ell} \sum_{k\in\Z} \theta_k^{j-\ell}(t_k-wx)^\ell \chi^{(s)}(wx-t_k)\\
&\qquad\qquad + w^s\sum_{k\in\Z}\widetilde{R}_{r,k,w}g(x)\,\chi^{(s)}(wx-t_k)\\
&= g^{(s)}(x) + w^s\sum_{k\in\Z}\widetilde{R}_{r,k,w}g(x)\,\chi^{(s)}(wx-t_k);
\end{align*}
hence, 
\begin{equation}\label{eq3.4a}
(S_w^\chi g)^{(s)}(x)-g^{(s)}(x)=w^s\sum_{k\in\Z} \widetilde{R}_{r,k,w}g(x)\,\chi^{(s)}(wx-t_k),\quad x\in\R.
\end{equation}

In addition, we will use the observation that
\begin{equation}\label{eq3.5}
\begin{split}
&\rho_{\alpha,\beta}(x)\big|g^{(r)}(u)-g^{(r)}(x)\big|\\
&\ =\rho_{\alpha,\beta}\left(\frac{x+u}{2}+\frac{x-u}{2}\right)\\
&\qquad\qquad\times \left|g^{(r)}\left(\frac{x+u}{2}+\frac{|u-x|}{2}\right)-g^{(r)}\left(\frac{x+u}{2}-\frac{|u-x|}{2}\right)\right|\\
&\ \le c(1+|u-x|^\delta)\,\rho_{\alpha,\beta}\left(\frac{x+u}{2}\right)
\left|\Delta_{|u-x|}g^{(r)}\left(\frac{x+u}{2}\right)\right|,\quad x,u\in\R,
\end{split}
\end{equation}
where at the last estimate we have applied \lemref{lrho}; to recall, $\delta\vcentcolon =\max\{\alpha,\beta\}$.

We will prove \eqref{eqJ} for $p=1$ and $p=\infty$ and then deduce it for $1<p<\infty$ by means of the Riesz-Thorin interpolation theorem.

\textit{Case 1}: $p=\infty$. By virtue of the definition of $|g|_{\infty,\alpha,\beta}^{(\lambda)}$, we have
\[
\rho_{\alpha,\beta}(x)\big|\Delta_h g^{(r)}(x)\big|\le (1+h^\delta)\,h^{\varrho} |g|^{(\lambda)}_{\infty,\alpha,\beta},\quad x\in\R,\ h\ge 0.
\]
Therefore, \eqref{eq3.5} yields 
\begin{equation}\label{eq3.6}
\rho_{\alpha,\beta}(x)\big|g^{(r)}(u)-g^{(r)}(x)\big|
 \le c(1+|u-x|^{2\delta})\,|u-x|^{\varrho}\, |g|^{(\lambda)}_{\infty,\alpha,\beta},\quad x,u\in\R.
\end{equation}

Next, if $0<\lambda\le 1$, then in view of \eqref{eq3.1}, we consider
\[
\frac{w}{\theta_k}\int_{t_k/w}^{t_{k+1}/w} \rho_{\alpha,\beta}(x)|g(u)-g(x)|\,du.
\]
By \eqref{eq3.6} with $r=0$, we have
\begin{multline}\label{eq3.7}
\frac{w}{\theta_k}\int_{t_k/w}^{t_{k+1}/w} \rho_{\alpha,\beta}(x)|g(u)-g(x)|\,du\\
\le c\,|g|^{(\lambda)}_{\infty,\alpha,\beta}\, \frac{w}{\theta_k}\int_{t_k/w}^{t_{k+1}/w}(1+|u-x|^{2\delta})\,|u-x|^\lambda du,
\quad x\in\R,\ w\ge 1,\ k\in\Z.
\end{multline}
Clearly,
\begin{equation}\label{eq3.8}
\begin{split}
&\frac{w}{\theta_k}\int_{t_k/w}^{t_{k+1}/w}(1+|u-x|^{2\delta})\,|u-x|^\lambda \,du\\
&\qquad\le 2\max\left\{\left|\frac{t_k}{w}-x\right|^\lambda, \left|\frac{t_{k+1}}{w}-x\right|^\lambda, 
\left|\frac{t_k}{w}-x\right|^{\lambda+2\delta}, \left|\frac{t_{k+1}}{w}-x\right|^{\lambda+2\delta} \right\}\\
&\qquad\le \frac{c}{w^\lambda}\big(1+|wx-t_k|^{\lambda+2\delta}\big),\quad x\in\R,\ w\ge 1,\ k\in\Z.
\end{split}
\end{equation}
For future reference, let us explicitly note that \eqref{eq3.8} is valid for any $\lambda\ge 0$.

Further, by virtue of (i) with $\gamma-\lambda-2\delta>1$, we have $M_0(\chi)<\infty$ and $M_{\lambda+2\delta}(\chi)<\infty$ (see, e.g., \cite[Lemma 2.3]{Dr:KSO2}), and then \eqref{eq3.1}, \eqref{eq3.7} and \eqref{eq3.8} yield
\begin{align*}
\rho_{\alpha,\beta}(x)|S_w^{\chi}g(x)-g(x)|
&\le \sum_{k\in\Z} \frac{w}{\theta_k}\int_{t_k/w}^{t_{k+1}/w} \rho_{\alpha,\beta}(x)|g(u)-g(x)|\,du\,|\chi(wx-t_k)|\\
&\le \frac{c}{w^\lambda}\,|g|^{(\lambda)}_{\infty,\alpha,\beta}\sum_{k\in\Z} \big(1+|wx-t_k|^{\lambda+2\delta}\big)
|\chi(wx-t_k)|\\
&\le \frac{c}{w^\lambda}\,|g|^{(\lambda)}_{\infty,\alpha,\beta},\quad x\in\R,\ w\ge 1.
\end{align*}

Thus, we have established \eqref{eqJ} for $p=\infty$ and $0<\lambda\le 1$.

Similarly, if $\lambda>1$, then, in view of \eqref{eq3.4}-\eqref{eq3.4a}, it will be sufficient to estimate $|\rho_{\alpha,\beta}(x)\widetilde{R}_{r,k,w}g(x)|$, where $\widetilde{R}_{r,k,w}g(x)$ is defined in \eqref{eq3.3}. 

By virtue of \eqref{eq3.6} and \eqref{eq3.8}, we arrive at
\begin{equation}\label{eq3.33}
\begin{split}
&\rho_{\alpha,\beta}(x)|\widetilde{R}_{r,k,w}g(x)|\\
&\qquad\le c\,\frac{w}{\theta_k}\,\int_{t_k/w}^{t_{k+1}/w}\left|\int_x^u |u-v|^{r-1} \rho_{\alpha,\beta}(x)\big|g^{(r)}(v)-g^{(r)}(x)\big| dv\right|du\\
&\qquad\le c\,|g|^{(\lambda)}_{\infty,\alpha,\beta}\,
\frac{w}{\theta_k}\,\int_{t_k/w}^{t_{k+1}/w}\left|\int_x^u |u-v|^{r-1} (1+|v-x|^{2\delta})\,|v-x|^{\varrho} dv\right|du\\
&\qquad\le c\,|g|^{(\lambda)}_{\infty,\alpha,\beta}\, 
\frac{w}{\theta_k}\,\int_{t_k/w}^{t_{k+1}/w} (1+|u-x|^{2\delta})\,|u-x|^\lambda du\\
&\qquad\le\frac{c}{w^\lambda}\,|g|^{(\lambda)}_{\infty,\alpha,\beta} \big(1+|wx-t_k|^{\lambda+2\delta}\big),
\quad x\in\R,\ w\ge 1,\ k\in\Z,
\end{split}
\end{equation}
and we use \eqref{eq3.4}-\eqref{eq3.4a} to complete the proof of \eqref{eqJ} just as for $\lambda\le 1$.

\textit{Case 2}: $p=1$. Now, by virtue of the definition of $|g|_{1,\alpha,\beta}^{(\lambda)}$, we have
\begin{equation}\label{eq3.9}
\int_\R \rho_{\alpha,\beta}(x)\big|\Delta_h g^{(r)}(x)\big|dx\le (1+h^\delta)\,h^{\varrho} |g|^{(\lambda)}_{1,\alpha,\beta},\quad h\ge 0.
\end{equation}

In order to be able to present the arguments below in a more concise form including both cases $\lambda\le 1$ and $\lambda>1$, we will consider a Lebesgue measurable nonnegative function $G(x,u)$ on $\R^2$, which we will specify at an appropriate stage of the proof as $|g(u)-g(x)|$, or
\[
\left|\int_x^u |u-v|^{r-1} \big|g^{(r)}(v)-g^{(r)}(x)\big| dv\right|.
\]

We will estimate the integral
\[
\int_\R \rho_{\alpha,\beta}(x)\left[\frac{w}{\theta_k}\int_{t_k/w}^{t_{k+1}/w} G(x,u)\,du\right] |\chi^{(s)}(wx-t_k)| dx,\quad k\in\Z.
\]
To this end, we change the order of integration and split the integral on $x$ into two parts---on $(-\infty,u]$ and $[u,+\infty)$. For the first part, we make the change of the variables $u=y+v,\ x=y-v$ in the double integral to arrive at
\begin{multline}\label{eq3.12}
\frac{w}{\theta_k}\,\int_{t_k/w}^{t_{k+1}/w}\left(\int_{-\infty}^u \rho_{\alpha,\beta}(x)\,G(x,u)\,|\chi^{(s)}(wx-t_k)|\,dx\right)du\\
\le cw\int_0^\infty \bigg(\int_{t_k/w-v}^{t_{k+1}/w-v} \rho_{\alpha,\beta}(y-v)\,G(y-v,y+v)\,|\chi^{(s)}(w(y-v)-t_k)|\,dy\bigg)dv.
\end{multline}

By virtue of $\chi^{(s)}\in C(\R)$ and assumption (i), we have
\begin{equation}\label{eq3.11}
|\chi^{(s)}(u)|\le \frac{c}{1+|u|^\gamma},\quad u\in\R.
\end{equation}
In addition, we take into account that $\theta_k\le\Theta$, to deduce from \eqref{eq3.11} that
\begin{multline*}
|\chi^{(s)}(w(y-v)-t_k)|\le \frac{c}{1+(wv)^\gamma},\\
y\in\left[\frac{t_k}{w}-v,\frac{t_{k+1}}{w}-v\right],\ v\ge 0,\ w\ge 1,\ k\in\Z.
\end{multline*}
Now, \eqref{eq3.12} yields
\begin{multline*}
\frac{w}{\theta_k}\,\int_{t_k/w}^{t_{k+1}/w}\left(\int_{-\infty}^u \rho_{\alpha,\beta}(x)\,G(x,u)\,|\chi^{(s)}(wx-t_k)|\,dx\right)du\\
\le cw\int_0^\infty \bigg(\int_{t_k/w-v}^{t_{k+1}/w-v} \frac{1}{1+(wv)^\gamma}\,\rho_{\alpha,\beta}(y-v)\,
G(y-v,y+v)\,dy\bigg)dv.
\end{multline*}
We sum these estimates on $k\in\Z$, to arrive at
\begin{multline}\label{eq3.10}
\sum_{k\in\Z} 
\frac{w}{\theta_k}\,\int_{t_k/w}^{t_{k+1}/w}\left(\int_{-\infty}^u \rho_{\alpha,\beta}(x)\,G(x,u)\,|\chi^{(s)}(wx-t_k)|\,dx\right)du\\
\le cw\int_0^\infty \frac{1}{1+(wv)^\gamma}\bigg(\int_\R \rho_{\alpha,\beta}(y-v)\,G(y-v,y+v)\,dy\bigg)dv.
\end{multline}

Similarly, by means of the change of the variables $u=y-v,\ x=y+v$, we arrive at
\begin{multline*}
\frac{w}{\theta_k}\,\int_{t_k/w}^{t_{k+1}/w}\left(\int_u^\infty \rho_{\alpha,\beta}(x)\,G(x,u)\,|\chi^{(s)}(wx-t_k)|\,dx\right)du\\
\le cw\int_0^\infty \bigg(\int_{t_k/w+v}^{t_{k+1}/w+v} \frac{1}{1+(wv)^\gamma}\,\rho_{\alpha,\beta}(y+v)\,
G(y+v,y-v)\,dy\bigg)dv;
\end{multline*}
hence,
\begin{multline}\label{eq3.15}
\sum_{k\in\Z} 
\frac{w}{\theta_k}\,\int_{t_k/w}^{t_{k+1}/w}\left(\int_u^\infty \rho_{\alpha,\beta}(x)\,G(x,u)\,|\chi^{(s)}(wx-t_k)|\,dx\right)du\\
\le cw\int_0^\infty \frac{1}{1+(wv)^\gamma}\bigg(\int_\R \rho_{\alpha,\beta}(y+v)\,G(y+v,y-v)\,dy\bigg)dv.
\end{multline}

Let $0<\lambda\le 1$. Then, with $G(x,u)=|g(u)-g(x)|$, we have $G(y-v,y+v)=G(y+v,y-v)=|\Delta_{2v} g(y)|$. In addition, \lemref{lrho} yields
\[
\rho_{\alpha,\beta}(y\pm v)\le c(1+v^\delta)\rho_{\alpha,\beta}(y),\quad y\in\R,\ v\ge 0.
\]

Therefore, estimates \eqref{eq3.10} and \eqref{eq3.15} with $s=0$ yield
\begin{multline*}
\sum_{k\in\Z} 
\int_\R \rho_{\alpha,\beta}(x)\left[\frac{w}{\theta_k}\,\int_{t_k/w}^{t_{k+1}/w} |g(u)-g(x)|\,du\right]|\chi(wx-t_k)|\,dx\\
\le cw\int_0^\infty \frac{1+v^\delta}{1+(wv)^\gamma}\bigg(\int_\R \rho_{\alpha,\beta}(y)\,|\Delta_{2v} g(y)|\,dy\bigg)dv.
\end{multline*}

Further, by virtue of \eqref{eq3.9}---now, $r=0$ and $\varrho=\lambda$---we have
\[
\int_\R \rho_{\alpha,\beta}(y)\,|\Delta_{2v} g(y)|\,dy \le 2(1+v^\delta)v^\lambda |g|^{(\lambda)}_{1,\alpha,\beta},\quad v\ge 0;
\]
hence,
\begin{multline}\label{eq3.35}
\sum_{k\in\Z} 
\int_\R \rho_{\alpha,\beta}(x)\left[\frac{w}{\theta_k}\,\int_{t_k/w}^{t_{k+1}/w} |g(u)-g(x)|\,du\right]|\chi(wx-t_k)|\,dx\\
\le cw\,|g|^{(\lambda)}_{1,\alpha,\beta} \int_0^\infty \frac{(1+v^{2\delta})v^\lambda}{1+(wv)^\gamma}dv
\le \frac{c}{w^\lambda}\,|g|^{(\lambda)}_{1,\alpha,\beta}
\end{multline}
since $\gamma-\lambda-2\delta>1$ and $w\ge 1$.

Now, in view of \eqref{eq3.1}, we arrive at
\begin{align*}
&\int_\R \rho_{\alpha,\beta}(x)|S_w^{\chi}g(x)-g(x)|\,dx\\
&\qquad\le \sum_{k\in\Z} \int_\R \rho_{\alpha,\beta}(x)
\left[\frac{w}{\theta_k}\int_{t_k/w}^{t_{k+1}/w} |g(u)-g(x)|\,du\right]|\chi(wx-t_k)|\,dx\\
&\qquad\le \frac{c}{w^\lambda}\,|g|^{(\lambda)}_{1,\alpha,\beta}.
\end{align*}
That completes the proof of \eqref{eqJ} for $p=1$ and $0<\lambda\le 1$.

Let $\lambda>1$. We will apply \eqref{eq3.10} and \eqref{eq3.15} with
\[
G(x,u)= \left|\int_x^u |u-v|^{r-1} \big|g^{(r)}(v)-g^{(r)}(x)\big| dv\right|.
\]
In order to estimate the inner integral on the right-hand side of these relations, we use that
\[
G(x,u)\le c|u-x|^{r-1}\left|\int_x^u \big|g^{(r)}(t)-g^{(r)}(x)\big| dt\right|
\]
and \lemref{lrho} to derive
\begin{align*}
&\int_\R \rho_{\alpha,\beta}(y-v)\,G(y-v,y+v)\,dy\\
&\qquad\le cv^{r-1} \int_\R \left(\int_{y-v}^{y+v} \rho_{\alpha,\beta}(y-v)\big|g^{(r)}(t)-g^{(r)}(y-v)\big|dt\right)dy\\
&\qquad= cv^{r-1} \int_\R \left(\int_0^{2v} \rho_{\alpha,\beta}(y-v)\big|g^{(r)}(t+y-v)-g^{(r)}(y-v)\big|dt\right)dy\\
&\qquad= cv^{r-1} \int_0^{2v} \left(\int_\R \rho_{\alpha,\beta}(y-v)\big|g^{(r)}(y-v+t)-g^{(r)}(y-v)\big|dy\right)dt\\
&\qquad\le cv^{r-1} \int_0^{2v} \bigg(\int_\R (1+t^\delta)\rho_{\alpha,\beta}\left(y-v+\frac{t}{2}\right)\left|\Delta_t g^{(r)}\left(y-v+\frac{t}{2}\right)\bigg|\,dy \right)dt\\
&\qquad\le cv^{r-1} (1+v^\delta)\int_0^{2v} \left(\int_\R 
\rho_{\alpha,\beta}\left(y-v+\frac{t}{2}\right)\left|\Delta_t g^{(r)}\left(y-v+\frac{t}{2}\right)\right|\,dy \right)dt\\
&\qquad= cv^{r-1} (1+v^\delta)\int_0^{2v} \left(\int_\R 
\rho_{\alpha,\beta}(y)|\Delta_t g^{(r)}(y)|\,dy \right)dt.
\end{align*}

Now, \eqref{eq3.9} yields
\[
\int_\R \rho_{\alpha,\beta}(y-v)\,G(y-v,y+v)\,dy\le cv^\lambda (1+v^{2\delta})\,|g|^{(\lambda)}_{1,\alpha,\beta}.
\]

Similarly, we show
\[
\int_\R \rho_{\alpha,\beta}(y+v)\,G(y+v,y-v)\,dy\le cv^\lambda (1+v^{2\delta})\,|g|^{(\lambda)}_{1,\alpha,\beta}.
\]

We use the last two estimates in \eqref{eq3.10} and \eqref{eq3.15} to arrive at
\begin{multline*}
\sum_{k\in\Z} \int_\R \rho_{\alpha,\beta}(x)
\left[\frac{w}{\theta_k}\,\int_{t_k/w}^{t_{k+1}/w} G(u,x)\,du\right]|\chi^{(s)}(wx-t_k)|\,dx\\
\le cw\,|g|^{(\lambda)}_{1,\alpha,\beta}\,\int_0^\infty \frac{(1+v^{2\delta})\,v^\lambda}{1+(wv)^\gamma}\,dv
\le \frac{c}{w^\lambda}\,|g|^{(\lambda)}_{1,\alpha,\beta}.
\end{multline*}

Since, by \eqref{eq3.3}, we have 
\[
|\widetilde{R}_{r,k,w}g(x)|\le c\,\frac{w}{\theta_k}\,\int_{t_k/w}^{t_{k+1}/w} G(u,x)\,du,
\]
then
\begin{equation}\label{eq3.36}
\sum_{k\in\Z} \int_\R \rho_{\alpha,\beta}(x) |\widetilde{R}_{r,k,w}g(x)|\,|\chi^{(s)}(wx-t_k)|\,dx
\le \frac{c}{w^\lambda}\,|g|^{(\lambda)}_{1,\alpha,\beta}
\end{equation}
and \eqref{eqJ} for $p=1$ and $\lambda>1$ follows from \eqref{eq3.4}-\eqref{eq3.4a}.

To complete the proof of the proposition, it remains to show that $(S_w^{\chi}g)^{(s)}\in L_{p,\alpha,\beta}(\R)$. For $s=0$ that is true by virtue of earlier results as we noted at the beginning of the section. For $s=r$, it follows from $g^{(r)}\in L_{p,\alpha,\beta}(\R)$ and \eqref{eqJ}. Similarly, for $s=1,\dotsc,r-1$, $r\ge 2$, we use \propref{pEmb} to get $g^{(s)}\in L_{p,\alpha,\beta}(\R)$ and then derive $(S_w^{\chi}g)^{(s)}\in L_{p,\alpha,\beta}(\R)$ from \eqref{eqJ}.
\end{proof}

Now, we proceed to two approximation properties of $S_w^\chi$ we need, specifically, to prove the converse estimate stated in \thmref{tconvLip}. Both are, however, of independent interest. The first one is a Bernstein-type inequality.

\begin{prop}\label{pBe}
Let $1\le p\le\infty$, $\lambda>0$ and $\alpha,\beta\ge 0$. Let $\chi\in C^{\lceil\lambda\rceil}(\R)$ be such that $\chi^{(j)}(u)=O(|u|^{-\gamma})$, as $u\to\pm\infty$, where $\gamma>1+\max\{\alpha,\beta\}$, for $j=0,\lceil\lambda\rceil -1,\lceil\lambda\rceil$.

Then for all $f\in L_{p,\alpha,\beta}(\R)$ and $w\ge 1$ there hold $S_w^\chi f\in\Lip(\lambda,L_{p,\alpha,\beta}(\R))$ and
\begin{equation}\label{eqBe}
|S_w^\chi f|^{(\lambda)}_{p,\alpha,\beta}  \le c\,w^\lambda \|f\|_{p,\alpha,\beta},
\end{equation}
where $c$ is a positive constant, whose value is independent of $f$ and $w$.
\end{prop}

\begin{proof}
Let $r\vcentcolon = \lceil\lambda\rceil - 1$, $\varrho=\lambda-r$ and $\delta\vcentcolon= \max\{\alpha,\beta\}$. 

As we observed at the beginning of the proof of the previous proposition, we have $S_w^\chi f\in C^r(\R)$ and
\begin{equation}\label{eq3.14a}
(S_w^\chi f)^{(r)}(x)=w^r\sum_{k\in\Z} \frac{w}{\theta_k}\int_{t_k/w}^{t_{k+1}/w}f(u)\,du\,\chi^{(r)}(wx-t_k),\quad x\in\R,\ w\ge 1.
\end{equation}
In addition, the remarks at the beginning of the section show that $S_w^\chi f,(S_w^\chi f)^{(r)}\linebreak[1]\in L_{p,\alpha,\beta}(\R)$ by virtue of the assumptions on $f$, $\chi$ and $\chi^{(r)}$. 

We proceed to establishing \eqref{eqBe}. In particular, it will complete the proof of $S_w^\chi f\in\Lip(\lambda,L_{p,\alpha,\beta}(\R))$.

As in the proof of the previous proposition, we will consider only the cases $p=1$ and $p=\infty$ and then make use of the Riesz-Thorin interpolation theorem.

\textit{Case 1}: $p=\infty$. We use \lemref{lrho} to get
\begin{equation}\label{eq3.17}
\begin{split}
&\rho_{\alpha,\beta}(x)\left|\frac{w}{\theta_k}\int_{t_k/w}^{t_{k+1}/w}f(u)\,du\right|\\
&\qquad\le c\,\frac{w}{\theta_k} \int_{t_k/w}^{t_{k+1}/w} (1+|u-x|^\delta)\rho_{\alpha,\beta}(u)|f(u)|\,du\\
&\qquad\le c \big(1+w^{-\delta}|wx-t_k|^\delta\big)\,\|f\|_{\infty,\alpha,\beta},\quad x\in\R,\ w\ge 1,\ k\in\Z.
\end{split}
\end{equation}

Now, \eqref{eq3.14a} yields
\begin{multline}\label{eq3.13}
\rho_{\alpha,\beta}(x)|\Delta_h(S_w^\chi f)^{(r)}(x)|
\le cw^r\,\|f\|_{\infty,\alpha,\beta} \\
\times\sum_{k\in\Z} \big(1+w^{-\delta}|wx-t_k|^\delta\big)\big|\Delta_{wh}\chi^{(r)}(wx-t_k)\big|.
\end{multline}

If $wh\le 1$, we use that
\begin{equation}\label{eq3.24}
\big|\chi^{(r+1)}(u)\big|\le\frac{c}{1+|u|^\gamma},\quad u\in\R,
\end{equation}
which holds because $\chi^{(r+1)}\in C(\R)$ and $\chi^{(r+1)}(u)=O(|u|^{-\gamma})$, as $u\to\pm\infty$, to get
\begin{equation}\label{eq3.18}
\begin{split}
\big|\Delta_{wh}\chi^{(r)}(wx-t_k)\big|
&\le \int_{-wh/2}^{wh/2} \big|\chi^{(r+1)}(wx-t_k+v)\big|\,dv\\
&\le cwh\max_{v\in [-1/2,1/2]} \frac{1}{1+|wx-t_k+v|^\gamma}\\
&\le \frac{c(wh)^\varrho}{1+|wx-t_k|^\gamma},\quad x\in\R,\ wh\le 1,\ k\in\Z.
\end{split}
\end{equation}
Therefore,
\begin{multline}\label{eq3.16}
\sum_{k\in\Z} \big(1+w^{-\delta}|wx-t_k|^\delta\big)\big|\Delta_{wh}\chi^{(r)}(wx-t_k)\big|\\
\le c(wh)^\varrho \sum_{k\in\Z} \frac{1+|wx-t_k|^\delta}{1+|wx-t_k|^\gamma}
\le c(1+h^\delta)(wh)^\varrho,\quad x\in\R,\ w\ge 1,\ wh\le 1,
\end{multline}
where, at the second estimate, we have used that $\gamma-\delta>1$.

If $wh>1$, we just use that
\begin{align*}
&\sum_{k\in\Z} \big(1+w^{-\delta}|wx-t_k|^\delta\big)\big|\Delta_{wh}\chi^{(r)}(wx-t_k)\big|\\
&\quad \le c\sum_{k\in\Z} \left[1+w^{-\delta}\left(\left|wx-t_k+\frac{wh}{2}\right|^\delta + (wh)^\delta\right)\right]\left|\chi^{(r)}\left(wx-t_k+\frac{wh}{2}\right)\right|\\
&\quad\quad + c\sum_{k\in\Z} \left[1+w^{-\delta}\left(\left|wx-t_k-\frac{wh}{2}\right|^\delta + (wh)^\delta\right)\right]\left|\chi^{(r)}\left(wx-t_k-\frac{wh}{2}\right)\right|\\
&\quad\le c(1+h^\delta)\,M_0\big(\chi^{(r)}\big) + cM_\delta\big(\chi^{(r)}\big),\quad x\in\R,\ w\ge 1,\ h>0.
\end{align*}
Since $\chi^{(r)}\in C(\R)$ and $\chi^{(r)}(u)=O(|u|^{-\gamma})$, as $u\to\pm\infty$, with $\gamma-\delta>1$, then $M_0\big(\chi^{(r)}\big),M_\delta\big(\chi^{(r)}\big)$ are finite; hence
\begin{multline}\label{eq3.21}
\sum_{k\in\Z} \big(1+w^{-\delta}|wx-t_k|^\delta\big)\big|\Delta_{wh}\chi^{(r)}(wx-t_k)\big|\\
 \le c(1+h^\delta)\le c(1+h^\delta)(wh)^\varrho,\quad x\in\R,\ w\ge 1,\ wh>1.
\end{multline}

Thus, \eqref{eq3.16}-\eqref{eq3.21} yield
\begin{multline}\label{eq3.19}
\sum_{k\in\Z} \big(1+w^{-\delta}|wx-t_k|^\delta\big)\big|\Delta_{wh}\chi^{(r)}(wx-t_k)\big|\\
 \le c(1+h^\delta)(wh)^\varrho,\quad x\in\R,\ w\ge 1,\ h>0.
\end{multline}

Estimates \eqref{eq3.13} and \eqref{eq3.19} imply 
\[
\rho_{\alpha,\beta}(x)|\Delta_h (S_w^\chi f)^{(r)}(x)|
\le cw^\lambda (1+h^\delta)\,h^\varrho \|f\|_{\infty,\alpha,\beta},\quad x\in\R,\ w\ge 1,\ h>0;
\]
hence
\[
\omega_1\big((S_w^\chi f)^{(r)},t\big)_{\infty,\alpha,\beta} \le cw^\lambda (1+t^\delta)\,t^\varrho \|f\|_{\infty,\alpha,\beta},\quad t>0,\ w\ge 1,
\]
which implies \eqref{eqBe} for $p=\infty$.

\textit{Case 2}: $p=1$. Similarly to \eqref{eq3.17}, we have
\begin{multline*}
\rho_{\alpha,\beta}(x)\left|\frac{w}{\theta_k}\int_{t_k/w}^{t_{k+1}/w}f(u)\,du\right|\\
\le cw\,\big(1+w^{-\delta}|wx-t_k|^\delta\big) \int_{t_k/w}^{t_{k+1}/w} \rho_{\alpha,\beta}(u)|f(u)|\,du,
\quad x\in\R,\ w\ge 1,\ k\in\Z.
\end{multline*}

Then, by \eqref{eq3.14a}, we have 
\begin{equation}\label{eq3.26}
\begin{split}
&\int_\R \rho_{\alpha,\beta}(x) |\Delta_h(S_w^\chi f)^{(r)}(x)|\,dx\\
&\qquad\le cw^{r+1}\sum_{k\in\Z} \int_\R \big(1+w^{-\delta}|wx-t_k|^\delta\big)|\Delta_{wh}\chi^{(r)}(wx-t_k)|\,dx\\
&\qquad\qquad\times\int_{t_k/w}^{t_{k+1}/w} \rho_{\alpha,\beta}(u)|f(u)|\,du.
\end{split}
\end{equation}

If $wh\le 1$, we apply \eqref{eq3.18} to get
\begin{align*}
&\int_\R \big(1+w^{-\delta}|wx-t_k|^\delta\big)|\Delta_{wh}\chi^{(r)}(wx-t_k)|\,dx\\
&\qquad \le c(wh)^\varrho \int_\R \frac{1+|wx-t_k|^\delta}{1+|wx-t_k|^\gamma}\,dx\\
&\qquad = cw^{\varrho-1} h^\varrho \int_\R \frac{1+|y|^\delta}{1+|y|^\gamma}\,dy = cw^{\varrho-1} h^\varrho\\
&\qquad \le cw^{\varrho-1} (1+h^\delta)\,h^\varrho,\quad w\ge 1,\ wh\le 1,\ k\in\Z,
\end{align*}
where we have taken into account that $\gamma-\delta>1$.

If $wh>1$, we use
\begin{align*}
&\int_\R \big(1+w^{-\delta}|wx-t_k|^\delta\big)|\Delta_{wh}\chi^{(r)}(wx-t_k)|\,dx\\
&\quad\le c\int_\R \left[1+w^{-\delta}\left(\left|wx-t_k+\frac{wh}{2}\right|^\delta + (wh)^\delta\right)\right]\left|\chi^{(r)}\left(wx-t_k+\frac{wh}{2}\right)\right| dx\\
&\quad\quad + c\int_\R \left[1+w^{-\delta}\left(\left|wx-t_k-\frac{wh}{2}\right|^\delta + (wh)^\delta\right)\right]\left|\chi^{(r)}\left(wx-t_k-\frac{wh}{2}\right)\right| dx\\
&\quad\le\frac{c}{w}\int_\R (1+|y|^\delta + h^\delta)\big|\chi^{(r)}(y)\big| dy\\
&\quad \le\frac{c(1+h^\delta)}{w}\int_\R \frac{1+|y|^\delta}{1+|y|^\gamma}\,dy
 =\frac{c(1+h^\delta)}{w}\\
&\quad\le cw^{\varrho-1} (1+h^\delta)\,h^\varrho,\quad w\ge 1,\ wh>1,\ k\in\Z,
\end{align*}
where we applied the analogue of \eqref{eq3.24} for $\chi^{(r)}$. It is valid by virtue of $\chi^{(r)}\in C(\R)$ and $\chi^{(r)}(u)=O(|u|^{-\gamma})$, as $u\to\pm\infty$.

Thus, we have shown
\begin{multline}\label{eq3.20}
\int_\R \big(1+w^{-\delta}|wx-t_k|^\delta\big)|\Delta_{wh}\chi^{(r)}(wx-t_k)|\,dx\\
\le cw^{\varrho-1} (1+h^\delta)\,h^\varrho,\quad w\ge 1,\ h>0,\ k\in\Z.
\end{multline}

Now, we derive from \eqref{eq3.26} and \eqref{eq3.20} the estimate
\begin{multline*}
\int_\R \rho_{\alpha,\beta}(x) |\Delta_h(S_w^\chi f)^{(r)}(x)|\,dx
\le cw^\lambda (1+h^\delta)\,h^\varrho \|f\|_{1,\alpha,\beta},\quad w\ge 1,\ h>0.
\end{multline*}

Consequently,
\[
\omega_1\big((S_w^\chi f)^{(r)},t\big)_{1,\alpha,\beta} \le cw^\lambda (1+t^\delta)\,t^\varrho \|f\|_{1,\alpha,\beta},\quad t>0,\ w\ge 1;
\]
hence \eqref{eqBe} follows for $p=1$.
\end{proof}
   
The second basic property of the considered approximation process we will use to prove the converse result is the uniform boundedness of $\{S_w^\chi\}_{w\ge 1}$ in the Lipschitz seminorm. 

\begin{prop}\label{pLipsemi}
Let $1\le p\le\infty$, $\lambda>0$ and $\alpha,\beta\ge 0$. Let $\chi\in C^{\lceil\lambda\rceil}(\R)$ be such that:
\begin{enumerate}
\renewcommand{\labelenumi}{(\roman{enumi})}

\item $\chi^{(j)}(u)=O(|u|^{-\gamma})$, as $u\to\pm\infty$, where $\gamma>\lambda+1+2\max\{\alpha,\beta\}$, for $j=0,\lceil\lambda\rceil -1,\lceil\lambda\rceil$,

\item $m_0^\tau(\chi,u)\equiv 1$,

\item $\displaystyle{\sum_{\ell=0}^j \binom{j+1}{\ell} \sum_{k\in\Z}\theta_k^{j-\ell} (t_k-u)^\ell\chi(u-t_k)\equiv 0,\quad j=1,\dotsc,\lceil\lambda\rceil-1}$, if $\lambda>1$.

\end{enumerate}

Then for all $g\in \Lip(\lambda,L_{p,\alpha,\beta}(\R))$ and $w\ge 1$ there hold $S_w^\chi g\in \Lip(\lambda,L_{p,\alpha,\beta}(\R))$ and
\begin{equation}\label{eqLipsemi}
|S_w^\chi g|^{(\lambda)}_{p,\alpha,\beta} \le c\,|g|^{(\lambda)}_{p,\alpha,\beta},
\end{equation}
where $c$ is a positive constant, whose value is independent of $g$ and $w$.
\end{prop}

\begin{proof}
We will use the same notations: $r\vcentcolon = \lceil\lambda\rceil - 1$, $\varrho=\lambda-r$ and $\delta\vcentcolon= \max\{\alpha,\beta\}$. 

The assertion that $S_w^\chi g\in \Lip(\lambda,L_{p,\alpha,\beta}(\R))$ was established in the previous proposition. In addition, by \propref{pJ} with $s=r$, we have $S_w^\chi g\in C^r(\R)$ and \eqref{eq3.14} with $s=r$ holds.

We will derive several identities. If $0<\lambda\le 1$, we use (ii) to get
\begin{equation}\label{eq3.30}
\begin{split}
\Delta_h S_w^\chi g(x)&=\sum_{k\in\Z} \frac{w}{\theta_k}\int_{t_k/w}^{t_{k+1}/w} g(u)\,du\,\Delta_{wh}\chi(wx-t_k)\\
&=\sum_{k\in\Z} \frac{w}{\theta_k}\int_{t_k/w}^{t_{k+1}/w} (g(u)-g(x))\,du\,\Delta_{wh}\chi(wx-t_k),\quad x\in\R.
\end{split}
\end{equation}

For the case $\lambda>1$, we show that
\begin{equation}\label{eq3.31}
\sum_{k\in\Z} \frac{w}{\theta_k}\int_{t_k/w}^{t_{k+1}/w} (u-x)^j du\,\chi^{(r)}(y-t_k)\equiv c_j,\quad j=0,\dotsc,r,
\end{equation}
where $c_j\in\R$, $j=0,\dotsc,r$. That will enable us to derive from \eqref{eq3.14} with $s=r$ and Taylor's formula \eqref{eqT} the identity 
\begin{equation}\label{eq3.32}
\begin{split}
&\Delta_h (S_w^\chi g)^{(r)}(x)=w^r\sum_{k\in\Z} \frac{w}{\theta_k}\int_{t_k/w}^{t_{k+1}/w} g(u)\,du\,
\Delta_{wh}\chi^{(r)}(wx-t_k)\\
&\qquad =w^r\sum_{k\in\Z} \frac{w}{\theta_k}\int_{t_k/w}^{t_{k+1}/w} \left(g(u)-\sum_{j=0}^r \frac{g^{(j)}(x)}{j!}(u-x)^j\right)du\,
\Delta_{wh}\chi^{(r)}(wx-t_k)\\
&\qquad =w^r\sum_{k\in\Z} \widetilde{R}_{r,k,w}g(x)\,\Delta_{wh}\chi^{(r)}(wx-t_k),\quad x\in\R,
\end{split}
\end{equation}
where $\widetilde{R}_{r,k,w}g(x)$ is defined in \eqref{eq3.3}.

Identities \eqref{eq3.31} easily follow from \eqref{eq3.23} and (i)-(iii) by virtue of Lemmas~\ref{lkerid} and \ref{lgenmom}. Indeed, \lemref{lkerid} with $s=r$ implies
\[
\sum_{\ell=0}^j \binom{j+1}{\ell} \sum_{k\in\Z}\theta_k^{j-\ell} (t_k-u)^\ell\chi^{(s)}(u-t_k)\equiv
\begin{cases}
0, &j=0,\dotsc,r-1,\\
(r+1)!, &j=r.
\end{cases}
\]
Then \eqref{eq3.23} and \lemref{lgenmom} with $\eta=\chi^{(r)}$ yield \eqref{eq3.31}.

\textit{Case 1}: $p=\infty$, $wh\le 1$. If $0<\lambda\le 1$, we use \eqref{eq3.30} and \eqref{eq3.7}-\eqref{eq3.8}, and if $\lambda>1$, we use \eqref{eq3.32} and \eqref{eq3.33} to arrive at
\begin{multline}\label{eq3.25}
\rho_{\alpha,\beta}(x)|\Delta_h (S_w^\chi g)^{(r)}(x)|
\le \frac{c}{w^\varrho}\,|g|^{(\lambda)}_{\infty,\alpha,\beta}\\
\times\sum_{k\in\Z} \big(1+|wx-t_k|^{\lambda+2\delta}\big)\,|\Delta_{wh}\chi^{(r)}(wx-t_k)|,\quad x\in\R,\ w\ge 1,\ k\in\Z.
\end{multline}

We apply (i) with $j=r+1$ to get, similarly to \eqref{eq3.16}, the estimate
\begin{multline*}
\sum_{k\in\Z} \big(1+|wx-t_k|^{\lambda+2\delta}\big)\big|\Delta_{wh}\chi^{(r)}(wx-t_k)\big|\\
\le c(1+h^\delta)(wh)^\varrho,\quad x\in\R,\ w\ge 1,\ wh\le 1,
\end{multline*}
hence, \eqref{eq3.25} yields
\begin{equation}\label{eq3.27}
\|\Delta_h (S_w^\chi g)^{(r)}\|_{\infty,\alpha,\beta}
\le c(1+h^\delta)\,h^\varrho\,|g|^{(\lambda)}_{\infty,\alpha,\beta},\quad wh\le 1.
\end{equation}

\textit{Case 2}: $p=1$, $wh\le 1$. By virtue of \eqref{eq3.18}, we have
\[
\big|\Delta_{wh}\chi^{(r)}(u)\big|
\le \frac{c(wh)^\varrho}{1+|u|^\gamma},\quad u\in\R,\ wh\le 1,\ k\in\Z.
\]
Therefore, \eqref{eq3.30} and \eqref{eq3.35} with $\Delta_{wh}\chi$ in place of $\chi$ if $\lambda\le 1$, and \eqref{eq3.32} and \eqref{eq3.36} with $\Delta_{wh}\chi^{(r)}$ in place of $\chi^{(s)}$ if $\lambda>1$ imply
\begin{equation}\label{eq3.27a}
\|\Delta_h (S_w^\chi g)^{(r)}\|_{1,\alpha,\beta}
\le c(1+h^\delta)\,h^\varrho\,|g|^{(\lambda)}_{1,\alpha,\beta},\quad wh\le 1.
\end{equation}

Now, we apply the Riesz-Thorin interpolation theorem to derive from \eqref{eq3.27} and \eqref{eq3.27a} the estimate
\begin{equation}\label{eq3.27b}
\|\Delta_h (S_w^\chi g)^{(r)}\|_{p,\alpha,\beta}
\le c(1+h^\delta)\,h^\varrho\,|g|^{(\lambda)}_{p,\alpha,\beta},\quad 1\le p\le\infty,\ wh\le 1.
\end{equation} 

\textit{Case 3}: $1\le p\le\infty$, $wh>1$. We use the estimate
\begin{equation}\label{eq3.28}
\begin{split}
\rho_{\alpha,\beta}(x)|\Delta_h (S_w^\chi g)^{(r)}(x)|
\le \rho_{\alpha,\beta}(x)\left|(S_w^\chi g)^{(r)}\left(x+\frac{h}{2}\right)-g^{(r)}\left(x+\frac{h}{2}\right)\right|\\
+\rho_{\alpha,\beta}(x)\left|(S_w^\chi g)^{(r)}\left(x-\frac{h}{2}\right)-g^{(r)}\left(x-\frac{h}{2}\right)\right|
+\rho_{\alpha,\beta}(x)|\Delta_h g^{(r)}(x)|.
\end{split}
\end{equation}
By virtue of \lemref{lrho}, we have
\begin{multline*}
\rho_{\alpha,\beta}(x)\left|(S_w^\chi g)^{(r)}\left(x\pm\frac{h}{2}\right)-g^{(r)}\left(x\pm\frac{h}{2}\right)\right|\\
\le c(1+h^\delta)\rho_{\alpha,\beta}\left(x\pm\frac{h}{2}\right) 
\left|(S_w^\chi g)^{(r)}\left(x\pm\frac{h}{2}\right)-g^{(r)}\left(x\pm\frac{h}{2}\right)\right|.
\end{multline*}
In addition, clearly, there holds
\[
\|\Delta_h g^{(r)}\|_{p,\alpha,\beta}\le (1+h^\delta)\,h^\varrho\,|g|^{(\lambda)}_{p,\alpha,\beta},\quad h>0.
\]

Now, \eqref{eq3.28} implies
\begin{multline*}
\|\Delta_h (S_w^\chi g)^{(r)}\|_{p,\alpha,\beta}\le c(1+h^\delta)\,\|(S_w^\chi g)^{(r)}-g^{(r)}\|_{p,\alpha,\beta}\\
+(1+h^\delta)\,h^\varrho\,|g|^{(\lambda)}_{p,\alpha,\beta}
,\quad h>0.
\end{multline*}
Next, we apply \propref{pJ} with $s=r$ and take into account that $w^{-1}<h$ to deduce
\begin{equation}\label{eq3.27c}
\|\Delta_h (S_w^\chi g)^{(r)}\|_{p,\alpha,\beta}\le (1+h^\delta)\,h^\varrho\,|g|^{(\lambda)}_{p,\alpha,\beta},\quad wh>1.
\end{equation}

Estimates \eqref{eq3.27b} and \eqref{eq3.27c} yield
\[
\|\Delta_h (S_w^\chi g)^{(r)}\|_{p,\alpha,\beta}\le (1+h^\delta)\,h^\varrho\,|g|^{(\lambda)}_{p,\alpha,\beta},\quad h>0,\ w\ge 1;
\]
hence 
\[
\omega_1((S_w^\chi g)^{(r)},t)_{p,\alpha,\beta}\le (1+t^\delta)\,t^\varrho\,|g|^{(\lambda)}_{p,\alpha,\beta},\quad t>0,\ w\ge 1;
\]
and \eqref{eqLipsemi} follows.
\end{proof}

\section{Proof of the main results}\label{MRprf}

We derive the main results by means of standard methods based on the basic assertions in the previous section.

\begin{proof}[Proof of \thmref{tdirLip}]
As we mentioned at the beginning of Section~\ref{BA}, the assertions that the series defining $S_w^\chi f(x)$ is uniformly convergent on the compact intervals of $\R$ and $S_w^\chi f\in L_{p,\alpha,\beta}(\R)\cap C(\R)$ were established in \cite[Propositions 3.1 and 3.3]{Dr:KSO2}.

Further, let $g\in\Lip(\lambda,L_{p,\alpha,\beta}(\R))$. Then, by virtue of \eqref{eqBound} and \propref{pJ} with $s=0$, we get
\begin{align*}
\|G_w^\chi f -f\|_{p,\alpha,\beta} &\le \|G_w^\chi(f-g)\|_{p,\alpha,\beta} + \|G_w^\chi g -g\|_{p,\alpha,\beta}
 + \|g-f\|_{p,\alpha,\beta}\\
&\le c\big(\|f-g\|_{p,\alpha,\beta} + w^{-\lambda}\,|g|_{p,\alpha,\beta}^{(\lambda)}\big).
\end{align*}
It remains to take the infimum on $g\in\Lip(\lambda,L_{p,\alpha,\beta}(\R))$ to arrive at \eqref{eqdir}.
\end{proof}

We proceed to the proof of the weak converse inequality.

\begin{proof}[Proof of \thmref{tconvLip}]
\propref{pBe} implies that $S_v^\chi f\in\Lip(\lambda,L_{p,\alpha,\beta}(\R))$ for any $v\ge 1$; therefore
\begin{equation}\label{eq4.1}
K_\lambda(f,w^{-\lambda})_{p,\alpha,\beta}\le \|f-S_v^\chi f\|_{p,\alpha,\beta} + w^{-\lambda}|S_v^\chi f|^{(\lambda)}_{p,\alpha,\beta},\quad w,v\ge 1.
\end{equation}
Next, we apply Propositions \ref{pBe} and \ref{pLipsemi} to get for any $g\in\Lip(\lambda,L_{p,\alpha,\beta}(\R))$ and $v\ge 1$
\begin{equation}\label{eq4.2}
|S_v^\chi f|^{(\lambda)}_{p,\alpha,\beta} 
\le |S_v^\chi (f-g)|^{(\lambda)}_{p,\alpha,\beta} + |S_v^\chi g|^{(\lambda)}_{p,\alpha,\beta}
\le c\left(v^\lambda \|f-g\|_{p,\alpha,\beta} + |g|^{(\lambda)}_{p,\alpha,\beta} \right).
\end{equation}

Inequalities \eqref{eq4.1} and \eqref{eq4.2} yield
\begin{multline*}
K_\lambda(f,w^{-\lambda})_{p,\alpha,\beta}\\
\le\|f-S_v^\chi f\|_{p,\alpha,\beta} 
+ c\left(\frac{v}{w}\right)^\lambda \Big(\|f-g\|_{p,\alpha,\beta} + v^{-\lambda}|g|^{(\lambda)}_{p,\alpha,\beta} \Big),\quad w,v\ge 1.
\end{multline*}
We take the infimum on $g\in\Lip(\lambda,L_{p,\alpha,\beta}(\R))$ and arrive at the assertion of the theorem.
\end{proof}

\begin{proof}[Proof of \corref{cOequiv}]
Assertion (a) directly follows from \thmref{tdirLip} with $\mu$ in place of $\lambda$.

We show (b) by an argument based on the Berens-Lorentz lemma \cite{Be-Lo} (or see, e.g., \cite[Chapter 10, Lemma 5.2]{De-Lo:CA}). We use the notation of \cite{De-Lo:CA}, as we write $\nu$ instead of $\alpha$. We apply the lemma with $\phi(x)\vcentcolon =K_\lambda(f,x^2)_{p,\alpha,\beta}$, $x=w^{-\lambda/2}$, $y=v^{-\lambda/2}$ and $\nu\vcentcolon =2\mu/\lambda\in (0,2)$. We set $\phi(0)\vcentcolon =0$.

Let $\|S_v^\chi f-f\|_{p,\alpha,\beta}=O(v^{-\mu})$. \thmref{tconvLip} yields
\[
K_\lambda(f,w^{-\lambda})_{p,\alpha,\beta}
\le C_f \left(v^{-\mu}+\left(\frac{v}{w}\right)^\lambda K_\lambda(f,v^{-\lambda})_{p,\alpha,\beta}\right),  
\]
where $C_f$ is a positive constant, whose value may depend on $f$, but not on $w$ and $v$. It is not necessarily the same at each occurrence.
 
Thus, we have
\[
\phi(x)\le C_f \left(y^\nu +\frac{x^2}{y^2}\,\phi(y)\right),\quad 0\le x\le y\le 1.
\]
Now, the Berens-Lorentz lemma implies $\phi(x)\le C_f x^\nu$, $0\le x\le 1$; hence
\begin{equation}\label{eq4.3}
K_\lambda(f,w^{-\lambda})_{p,\alpha,\beta}\le C_f w^{-\mu},\quad w\ge 1.
\end{equation}

Next, we will estimate $\omega_{\lceil\lambda\rceil}(f,t)_{p,\alpha,\beta}$ by $K_\lambda(f,t^\lambda)_{p,\alpha,\beta}$ from above for $0<t\le 1$. We use basic properties of the modulus of smoothness and \eqref{Lipsn2} with $t\le 1$ to get for any $g\in\Lip(\lambda,L_{p,\alpha,\beta}(\R))$ the relations
\begin{align*}
\omega_{\lceil\lambda\rceil}(f,t)_{p,\alpha,\beta} &\le \omega_{\lceil\lambda\rceil}(f-g,t)_{p,\alpha,\beta} + \omega_{\lceil\lambda\rceil}(g,t)_{p,\alpha,\beta}\\
&\le c\big(\|f-g\|_{p,\alpha,\beta} + t^{r_\lambda}\omega_1(g^{(r_\lambda)},t)_{p,\alpha,\beta}\big)\\
&\le c\big(\|f-g\|_{p,\alpha,\beta} + t^\lambda |g|^{(\lambda)}_{p,\alpha,\beta}\big),\quad 0<t\le 1.
\end{align*}
We take the infimum on $g\in\Lip(\lambda,L_{p,\alpha,\beta}(\R))$ and arrive at
\[
\omega_{\lceil\lambda\rceil}(f,t)_{p,\alpha,\beta}\le c\,K_\lambda(f,t^\lambda)_{p,\alpha,\beta},\quad 0<t\le 1.
\]
Then \eqref{eq4.3} yields
\begin{equation}\label{eq4.5}
\omega_{\lceil\lambda\rceil}(f,t)_{p,\alpha,\beta}\le C_f t^\mu,\quad 0<t\le 1,
\end{equation}
and the proof of (b) is completed.
\end{proof}

\begin{proof}[Proof of \corref{cOequiv2}]
The implication $(\Leftarrow)$ is given in \corref{cOequiv}(a). For the other direction, in view of \corref{cOequiv}(b), it is enough to show that \eqref{eq4.5} with $\alpha=\beta=0$ implies that $f\in\Lip(\mu,L_p(\R))$ if $\mu$ is not an integer. 

If $\lceil\mu\rceil=\lceil\lambda\rceil=1$, relation \eqref{eq4.5} directly yields $f\in\Lip(\mu,L_p(\R))$. 

If $1=\lceil\mu\rceil<\lceil\lambda\rceil$, we apply the Marchaud inequality (see, e.g., \cite[Chapter 2, Theorem 8.1]{De-Lo:CA}) and \eqref{eq4.5} to get
\begin{equation}\label{eq4.4}
\omega_1(f,t)_p\le ct \int_t^\infty \frac{\omega_{\lceil\lambda\rceil}(f,s)_p}{s^2}\,ds
\le C_f t^\mu,\quad 0<t\le 1.
\end{equation}
Here, we use that $\mu\ne 1$. Consequently, $f\in\Lip(\mu,L_p(\R))$.

If $r_\mu\ge 1$, we apply an inequality due to Johnen and Scherer \cite{Jo-Sc} (or see, e.g., \cite[Chapter 6, Theorem 3.1]{De-Lo:CA}) to get from \eqref{eq4.5} that $f\in AC_{loc}^{r_\mu-1}(\R)$, $f^{(r_\mu)}\in L_p(\R)$ and          
\begin{equation}\label{eq4.6}
\omega_{\lceil\lambda\rceil-r_\mu}(f^{(r_\mu)},t)_p\le c\int_0^t \frac{\omega_{\lceil\lambda\rceil}(f,s)_p}{s^{r_\mu+1}}\,ds
\le C_f t^{\varrho_\mu},\quad 0<t\le 1.
\end{equation}
If we consider $CB(\R)$ in place of $L_\infty(\R)$, we have $f\in C^{r_\mu}(\R)$ with bounded derivatives.

If $\lceil\mu\rceil=\lceil\lambda\rceil$, relation \eqref{eq4.6} implies $f\in\Lip(\mu,L_p(\R))$. 

If $\lceil\mu\rceil<\lceil\lambda\rceil$, we apply \eqref{eq4.4} w.r.t.~$f^{(r_\mu)}$ and \eqref{eq4.6} to get
\[
\omega_1(f^{(r_\mu)},t)_p\le ct \int_t^\infty \frac{\omega_{\lceil\lambda\rceil-r_\mu}(f^{(r_\mu)},s)_p}{s^2}\,ds
\le C_f t^{\varrho_\mu},\quad 0<t\le 1.
\]
Again, we take into account that $\mu$ is not an integer, hence $\varrho_\mu\ne 1$. As above, the latter yields $f\in\Lip(\mu,L_p(\R))$.
\end{proof}

\section{Examples and comparison with earlier results}\label{Ex}

We will demonstrate the effectiveness of the main results on three kernels---the Fej\'er kernel, the Bochner-Riesz kernel and the Arctangent kernel. We will consider only the unweighted case $\rho_{0,0}\equiv 1$ and $S_w^\chi$ with $t_k=k$, though their usefulness is sometimes clearer when the nodes are not equidistant, or the space is weighted in the proper sense. We give more details about the latter below. If $p=\infty$, the results hold with $CB(\R)$ in place of $L_\infty(\R)$, as well.

\subsection{The Fej\'er kernel}

The Fej\'er kernel is given by
\[
\Phi(u):=\frac{1}{2}\left(\frac{\sin \frac{\pi u}{2}}{\frac{\pi u}{2}}\right)^2,\quad u\in\R.
\]
Its Fourier transform is (see, e.g., \cite[p.~203]{Bu-Ne})
\[
\widehat{\Phi}(v)=
\begin{cases}
1-\frac{|v|}{\pi}, & |v|\le\pi,\\
0, &|v|>\pi.
\end{cases}
\]
Then, by virtue of \remref{r1} with $j=0$, there holds $m_0(\Phi,u)\equiv 1$. We have that $M_1(\Phi)$ is not finite (see, e.g., \cite[p.~5]{Ca-Co}); hence Theorem A is not applicable even if assumption (i) in it is relaxed to $M_1(\chi)<\infty$. Similarly, \cite[Theorem 6.4]{Co-Vi} and \cite[Theorems 5.1 and 5.4]{Co-Vi:2} are not either. However, \corref{cOequiv2} is and yields the following characterization.

\begin{prop}
Let $1\le p\le\infty$, $f\in L_p(\R)$ and $0<\mu<1$. Then
\[
\|S_w^\Phi f-f\|_p=O(w^{-\mu}) \iff f\in\Lip(\mu,L_p(\R)).
\]
\end{prop}

\begin{proof}
We fix $\lambda\in (\mu,1)$ and apply \corref{cOequiv2} with $\chi=\Phi$. We have that $\Phi\in C^1(\R)$. In addition, we have $\Phi(u)=O(|u|^{-2})$ and $\Phi'(u)=O(|u|^{-2})$, as $u\to\pm\infty$; thus $\Phi$ satisfies assumption (i) with $\gamma=2$. As we noted above, $\Phi$ satisfies (ii) in \corref{cOequiv2}. Then the corollary implies the assertion of the proposition.
\end{proof}

A direct estimate of the rate of approximation of $S_w^\Phi$ in the uniform norm on $\R$ by $\omega_1(f,\log w/w)_\infty$ was proved in \cite[Corollary 5.1]{Ca-Co}.

\subsection{The Bochner-Riesz kernel}

The Bochner-Riesz kernel of order $\kappa>0$ is defined by
\[
b_\kappa(u) \vcentcolon=
\frac{2^\kappa}{\sqrt{2\pi}}\Gamma(\kappa +1) |u|^{-\kappa-1/2}J_{\kappa+1/2}(|u|),\quad u\in\R,
\]
where $\Gamma$ is the gamma function and $J_\nu$ is the Bessel function of the first kind of order $\nu$ (see, e.g., \cite[pp.~467--468]{Bu-Ne}). 

The Fourier transform of $b_\kappa$ is (see, e.g., \cite[p.~468]{Bu-Ne}) is
\[
\widehat{b_\kappa}(v)=
\begin{cases}
(1-v^2)^\kappa, & |v|\le 1, \\ 
0, & |v|>1.
\end{cases}
\]

We have $b_\kappa\in C^\infty(\R)$. As is known (see \cite[p.~364]{Ab-St}),
\[
J_\nu(x)=\sqrt{\frac{2}{\pi x}}\left(\cos\left(x-\frac{\nu\pi}{2}-\frac{\pi}{4}\right) + O(|x|^{-1})\right),\quad x\to\pm\infty.
\]
Consequently, $b_\kappa(u)=O(|u|^{-\kappa-1})$, as $u\to\pm\infty$; moreover, $M_\lambda(b_\kappa)<\infty$ iff $\lambda<\kappa$. In addition, since $J'_\nu(x)=(J_{\nu-1}(x)-J_{\nu+1}(x))/2$ (see, e.g., \cite[p.~361]{Ab-St}), then $b_\kappa^{(j)}(u)=O(|u|^{-\kappa-1})$, as $u\to\pm\infty$, for any positive integer $j$, too. We have $m_0(b_\kappa,u)\equiv 1$ for any $\kappa>0$ (by, e.g., \remref{r1} with $j=0$).

Theorem A, \cite[Theorem 6.4]{Co-Vi} (in particular, see \cite[Corollary 7.1]{Co-Vi}) and \cite[Theorems 5.1 and 5.4]{Co-Vi:2} yield
\begin{equation}\label{eqB-R}
\|S_w^{b_\kappa} f-f\|_p=O(w^{-\mu}) \iff f\in\Lip(\mu,L_p(\R)),
\end{equation}
where $0<\mu<1$, with various lower bounds for $\kappa$, the lowest being $\kappa>1$. As in the previous subsection, \corref{cOequiv2} with $\lambda\in (\mu,1)$ such that $\lambda<\kappa$, and $\gamma=\kappa+1$ extends \eqref{eqB-R} to the following.

\begin{prop}
Let $1\le p\le\infty$, $f\in L_p(\R)$, $0<\mu<1$ and $\kappa>\mu$. Then
\begin{equation}\label{eqpB-R}
\|S_w^{b_\kappa} f-f\|_p=O(w^{-\mu}) \iff f\in\Lip(\mu,L_p(\R)).
\end{equation}
In particular, we have
\[
\|S_w^{b_1} f-f\|_p=O(w^{-\mu}) \iff f\in\Lip(\mu,L_p(\R)),
\]
where $0<\mu<1$.
\end{prop}

The approach in \cite{Ko} is much more efficient than the one discussed in the present paper at least for band-limited kernels. It yields \eqref{eqpB-R} for all $0<\mu<1$ and $\kappa>0$ (see \cite[Proposition 4.6]{Ko}). However, it is not applicable in spaces of continuous functions, or when the nodes $t_k$ are not equidistant. In $CB(\R)$, we can use results in \cite{Ko-Sk:5} to get \eqref{eqpB-R} for all $\kappa>0$ (see, e.g., \cite[Example 3]{Ko-Sk:5} with $s=2$ and $d=1$, where a basically stronger relations than the ones in \cite[Proposition 5.2]{Dr:KSO4} were established).

To include an example of a kernel which satisfies assumptions (ii) and (iii) in the assertions in Section~\ref{MR} with $t_k=k$ and $j=1$, we consider
\[
\zeta_\kappa(u)\vcentcolon =b_\kappa\left(u-\frac{1}{2}\right),\quad u\in\R.
\]
Similarly, we can use a linear combination of translates of the Bochner-Riesz kernel, borrowing the idea from \cite[Section 5.2.2]{Bu-St}, to construct a kernel which satisfies (ii) and (iii) for all positive integers $j$ up to a fixed value.

Clearly, $\zeta_\kappa\in C^\infty(\R)$, $\zeta_\kappa^{(j)}(u)=O(|u|^{-\kappa-1})$, as $u\to\pm\infty$, for any $j\in\N_0$, and $\widehat{\zeta_\kappa}(v)=e^{-iv/2}\widehat{b_\kappa}(v)$, $v\in\R$. Therefore, by virtue of \remref{r1}, we have $
m_0(\zeta_\kappa,u)\equiv 1$, $\kappa>0$.

In addition, if $\kappa>1$, the observations in \remref{r1} show that
\begin{equation}\label{eqZ2}
\sum_{\ell=0}^1 \binom{2}{\ell} m_\ell(\zeta_\kappa,u)=m_0(\zeta_\kappa,u)+2m_1(\zeta_\kappa,u)\equiv 0,\quad\kappa>1.
\end{equation}
Indeed, we have $\widehat{\zeta_\kappa}\in C^1(\R)$, $\widehat{\zeta_\kappa}(0)=1$, $\widehat{\zeta_\kappa}'(0)=-i/2$ and $\widehat{\zeta_\kappa}(2k\pi)=\widehat{\zeta_\kappa}'(2k\pi)=0$ for $k\ne 0$; hence
\[
\begin{cases}
\widehat{\zeta_\kappa}(0)=1, \\
\noalign{\vskip3pt}
\widehat{\zeta_\kappa}(0)-2i\widehat{\zeta_\kappa}'(0)=0,\\
\noalign{\vskip3pt}
\widehat{\zeta_\kappa}^{(j)}(2\pi k)=0,\quad k\in\Z,\ k\neq 0,\ j=0,1.
\end{cases}
\]

The following characterization of the rate of approximation of $S_w^{\zeta_\kappa}$ holds.

\begin{prop}
Let $1\le p\le\infty$, $f\in L_p(\R)$, $0<\mu<2$ and $\kappa>\mu$. The following assertions hold:

\begin{enumerate}
\renewcommand{\labelenumi}{(\alph{enumi})}

\item If $f\in\Lip(\mu,L_p(\R))$, then $\|S_w^{\zeta_\kappa} f-f\|_p=O(w^{-\mu})$.

\item If $\|S_w^{\zeta_\kappa} f-f\|_p=O(w^{-\mu})$, where $0<\mu<1,\kappa$, then $\omega_1(f,t)_p=O(t^\mu)$.

\item If $\|S_w^{\zeta_\kappa} f-f\|_p=O(w^{-\mu})$, where $0<\mu<2,\kappa$, then $\omega_2(f,t)_p=O(t^\mu)$.

\item If, in addition, $\mu\ne 1$, then
\[
\|S_w^{\zeta_\kappa} f-f\|_p=O(w^{-\mu}) \iff f\in\Lip(\mu,L_p(\R)).
\]
\end{enumerate}
In particular, we have
\[
\|S_w^{\zeta_2} f-f\|_p=O(w^{-\mu}) \iff f\in\Lip(\mu,L_p(\R)).
\]
where $0<\mu<2$ and $\mu\ne 1$.
\end{prop}

\begin{proof}
If $\mu<1$, we fix $\lambda\in (\mu,1]$, and if $\mu\ge 1$, we fix $\lambda\in (\mu,2]$, as in both cases, in addition, we require that $\lambda<\kappa$. We apply Corollaries~\ref{cOequiv} and \ref{cOequiv2} with $\gamma=\kappa+1$, and $\alpha=\beta=0$ in the former. 

Clearly, assumptions (i) and (ii) are satisfied. 

If $\mu<1$, then $\lambda\le 1$ and assumption (iii) is irrelevant. If $\mu\ge 1$, then $\kappa>1$ and $\lceil\lambda\rceil=2$ and we have (iii) by virtue of \eqref{eqZ2}.

Now, \corref{cOequiv} implies assertions (a)-(c), and \corref{cOequiv2}---(d). More precisely, in the context of the above considerations, \corref{cOequiv}(b) yields (c) for $\mu\ge 1$, and to complete its proof for $\mu<1$, we need to take into account the elementary property $\omega_2(f,t)_p\le 2 \omega_1(f,t)_p$ and apply (b).
\end{proof}

\subsection{The Arctangent kernel}

The last example presents a kernel, which is neither band-limited, nor time-limited. To be explicit, the main results in the paper show no improvement over previous classical ones in the case of time-limited kernels, and they are not as strong as the results in \cite{Ko}, which are especially effective for band-limited kernels.

We consider the kernel
\[
\varkappa(u)\vcentcolon =\frac{1}{\pi}\arctan\frac{4}{4u^2+3},\quad u\in\R.
\]
Clearly, $\varkappa\in C^\infty(\R)$, $\varkappa(u)=O(|u|^{-2})$ and $\varkappa'(u)=O(|u|^{-3})$ as $u\to\pm\infty$. Moreover, we have that $\varkappa(u)$ behaves as $|u|^{-2}$ at infinity, and, as can be further derived, $M_1(\varkappa)$ is not finite. 

Next, we show that $m_0(\varkappa,u)\equiv 1$ the same way as in the previous examples. In order to easily calculate its Fourier transform, we use that $\varkappa$ is the convolution of the functions
\[
\varkappa_1(u)\vcentcolon =\frac{1}{\pi(1+u^2)}\quad\text{and}\quad
\varkappa_2(u)\vcentcolon =\begin{cases}
1, &|u|\le\frac{1}{2},\\
0, &|u|>\frac{1}{2}.
\end{cases}
\]
As is known and quite standard to get (see, e.g., \cite[pp.~515--516]{Bu-Ne}), we have
\[
\widehat{\varkappa_1}(v)=e^{-|v|}\quad\text{and}\quad
\widehat{\varkappa_2}(v)=\frac{\sin \frac{v}{2}}{\frac{v}{2}},\quad v\in\R.
\]
Consequently,
\[
\widehat{\varkappa}(v)=e^{-|v|} \frac{\sin \frac{v}{2}}{\frac{v}{2}},\quad v\in\R;
\]
hence $m_0(\varkappa,u)\equiv 1$. 

Now, \corref{cOequiv2} implies the following characterization.

\begin{prop}
Let $1\le p\le\infty$, $f\in L_p(\R)$ and $0<\mu<1$. Then
\[
\|S_w^\varkappa f-f\|_p=O(w^{-\mu}) \iff f\in\Lip(\mu,L_p(\R)).
\]
\end{prop}

{\footnotesize \noindent Borislav R. Draganov\newline
Department of Mathematics and Informatics\newline
Sofia University ``St. Kliment Ohridski''\newline
5 James Bourchier Blvd.\newline
1164 Sofia\newline
Bulgaria\newline
and\newline
Institute of Mathematics and Informatics\newline
Bulgarian Academy of Sciences\newline
bl. 8 Acad. G. Bonchev Str.\newline
1113 Sofia\newline
Bulgaria\newline
bdraganov@fmi.uni-sofia.bg }

\end{document}